\documentclass[preprint]{elsarticle}

\ifdefined\XeTeXversion\else
\ifdefined\pdfmapfile
\pdfmapfile{+cm.map}
\pdfmapfile{+cmextra.map}
\pdfmapfile{+symbols.map}
\pdfmapfile{+ps2pk35.map}
\fi\fi

\usepackage{amsmath,amsthm,amssymb}
\usepackage{mathtools}
\usepackage{times}
\usepackage{enumerate}
\usepackage{enumitem}
\usepackage{url}
\usepackage{lineno}
\usepackage{microtype}
\microtypesetup{expansion=false}
\usepackage[american]{babel}
\usepackage{indentfirst}
\usepackage{geometry}
\usepackage{epsfig}
\usepackage{xcolor}
\usepackage{hyperref}
\usepackage[nameinlink,noabbrev]{cleveref}
\newtheorem{result}{\textbf{Theorem}}
\newtheorem{proposition}{Proposition}[section]
\newtheorem{lemma}{Lemma}[section]
\newtheorem{definition}{Definition}[section]

\numberwithin{equation}{section}

\allowdisplaybreaks

\definecolor{linkblue}{RGB}{25,78,132}
\hypersetup{
 colorlinks=true,
 linkcolor=linkblue,
 citecolor=linkblue,
 urlcolor=linkblue,
 pdftitle={Adding viscosity can destroy stochastic homogenization of quasiconvex Hamilton--Jacobi equations},
 pdfauthor={Guyu Jin}
}

\newcommand{\rv}[1]{\mathbf{#1}}
\newcommand{\R}{\mathbb{R}}
\newcommand{\T}{\mathbb{T}}
\newcommand{\Pp}{\mathbb{P}}
\newcommand{\eps}{\epsilon}
\newcommand{\Hbar}{\overline H}

\begin{document}
\baselineskip=15pt

\begin{frontmatter}

\title{Adding viscosity can destroy stochastic homogenization of quasiconvex Hamilton--Jacobi equations}

\author[utokyo]{Guyu Jin}
\ead{guyu567@g.ecc.u-tokyo.ac.jp}

\address[utokyo]{Graduate School of Mathematical Sciences,
The University of Tokyo, 3 Chome-8-1 Komaba, Meguro City,
Tokyo 153-8902, Japan}

\begin{abstract}
In this paper, we give two results on stochastic homogenization of Hamilton--Jacobi equations with stationary coefficients under a measure-preserving ergodic group of translations.
In one dimension, under the stated growth and regularity assumptions, we prove homogenization for possibly nonconvex superlinear Hamiltonians with diffusion coefficients that may vanish.
In every dimension $d\geq2$, we construct a superlinear quasiconvex Hamiltonian for which the inviscid equation homogenizes and adding a positive constant diffusion destroys homogenization.
The construction combines the periodic example of Kosygina and Yilmaz (2026) ~\cite{KY}, in which the effective Hamiltonian loses quasiconvexity, with an example to show nonconvergence for nonconvex Hamilton-Jacobi equations in a random media based on a strict saddle point given by Feldman and Souganidis (2017)~\cite{FS}.
\end{abstract}

\begin{keyword}
stochastic homogenization \sep viscous Hamilton--Jacobi equations \sep
nonconvex Hamiltonians \sep degenerate diffusion \sep quasiconvexity \sep
nonhomogenization
\end{keyword}

\end{frontmatter}

\section{Introduction and main results}
\label{intro:sec}

\subsection{Setting of the problem}

Let $d\geq1$ and let $\eps>0$. We consider the viscous Hamilton--Jacobi equation
\begin{equation}\label{eq:global}
 \begin{cases}
 \partial_tu^\eps
 -\eps\operatorname{tr}\!\left(A\!\left(\dfrac{x}{\eps},\omega\right)
 D^2u^\eps\right)
 +H\!\left(\dfrac{x}{\eps},Du^\eps,\omega\right)=0
 &\text{in }\R^d\times(0,\infty),\\[2mm]
 u^\eps(x,0,\omega)=g(x)
 &\text{on }\R^d,
 \end{cases}
\end{equation}
where, for each $\omega\in\Omega$, $u^\eps(\cdot,\cdot,\omega):\R^d\times[0,\infty)\to\R$ is the unknown function.
Here $\Omega$ is a Polish space. The given diffusion matrix $A$ maps $\R^d\times\Omega$ into the symmetric $d\times d$ matrices. The Hamiltonian $H:\R^d\times\R^d\times\Omega\to\R$ and the initial datum $g:\R^d\to\R$ are also given.

Let $\Pp$ be a probability measure on the Borel sigma-algebra of $\Omega$, and let $\mathcal F$ be its $\Pp$-completion. Let
$(\tau_y)_{y\in\R^d}$ be a translation group on $\Omega$ for which
$(y,\omega)\mapsto\tau_y\omega$ is jointly Borel measurable on
$\R^d\times\Omega$. Each fixed $\tau_y$ preserves the Borel probability measure and is
measurable and measure-preserving on
$(\Omega,\mathcal F,\Pp)$. Thus $\tau_0$ is the identity,
$\tau_{x+y}=\tau_x\circ\tau_y$, and
$\Pp(\tau_y^{-1}E)=\Pp(E)$ for every $E\in\mathcal F$. We assume that the group
$(\tau_y)_{y\in\R^d}$ is ergodic: if
\[
 \Pp(E\mathbin{\triangle}\tau_y^{-1}E)=0
 \quad\text{for every }y\in\R^d,
\]
then $\Pp(E)\in\{0,1\}$.

\begin{definition}
The coefficients $A$ and $H$ are \emph{stationary} with respect to the
translation group $(\tau_y)_{y\in\R^d}$ if
\[
 A(x+y,\omega)=A(x,\tau_y\omega),\qquad
 H(x+y,p,\omega)=H(x,p,\tau_y\omega)
\]
for every $x,y,p\in\R^d$ and $\omega\in\Omega$.
\end{definition}

We assume that $A$ and $H$ are jointly measurable and stationary. There
are constants $\kappa\geq0$, $\alpha_0,\alpha_1>0$ and $\gamma>1$ such that,
for every $x,y,p,q\in\R^d$ and $\omega\in\Omega$, the following hold.
\begin{itemize}
\item[(A).] \textbf{Diffusion.} $A=\sigma\sigma^T$, where $\sigma$ is a
jointly measurable stationary field of $d\times d$ matrices and
\begin{equation}\label{one:A}
 |\sigma(x,\omega)|\leq1,\qquad
 |\sigma(x,\omega)-\sigma(y,\omega)|\leq\kappa|x-y|.
\end{equation}
Here $|\sigma|=(\operatorname{tr}(\sigma\sigma^T))^{1/2}$ is the Frobenius
norm.
\item[(H1).] \textbf{Growth.}
\begin{equation}\label{one:H1}
 \alpha_0|p|^\gamma-\frac1{\alpha_0}
 \leq H(x,p,\omega)\leq\alpha_1(|p|^\gamma+1).
\end{equation}
\item[(H2).] \textbf{Continuity.}
\begin{equation}\label{one:H2}
\begin{aligned}
 |H(x,p,\omega)-H(y,q,\omega)|\leq\alpha_1\Bigl(
 &(|p|+|q|+1)^{\gamma-1}|p-q|
 +(|p|^\gamma+1)|x-y|\Bigr).
\end{aligned}
\end{equation}
\end{itemize}
Note that $A$ may be degenerate or identically zero. We can reduce any fixed upper bound on $|\sigma|$ to $1$ by rescaling time and $H$. In dimension one, we write $A=a$ and may take $\sigma=\sqrt a$.
We assume $g\in\mathrm{UC}(\R^d)$, the space of all uniformly continuous real-valued functions on $\R^d$, including unbounded ones.

Lions, Papanicolaou, and Varadhan~\cite{LPV1987} introduced the homogenization theory for first-order Hamilton--Jacobi equations in periodic media. Evans~\cite{Evans1989,Evans1992} introduced the perturbed test function method and extended periodic homogenization to fully nonlinear equations.

Souganidis~\cite{Souganidis1999} and Rezakhanlou and Tarver~\cite{RezakhanlouTarver2000} independently proved stochastic homogenization for first-order Hamilton--Jacobi equations in stationary ergodic media for coercive Hamiltonians that are convex in the momentum variable.
Lions and Souganidis~\cite{LionsSouganidis2005}
and Kosygina, Rezakhanlou, and Varadhan~\cite{KRV2006} later treated convex
viscous equations. Lions and Souganidis~\cite{LionsSouganidis2005} also allowed degenerate
diffusion under additional assumptions.
Armstrong and Tran~\cite{ArmstrongTran2014} proved qualitative
homogenization for convex Hamiltonians under general coercivity assumptions.
Armstrong and Tran~\cite{ArmstrongTran2015} also studied well-posedness
for convex viscous equations. Armstrong and Cardaliaguet~\cite{ArmstrongCardaliaguet2015}
proved quantitative rates under finite-range dependence. Cardaliaguet and
Souganidis~\cite{CardaliaguetSouganidis2017} studied correctors for equations
with possibly degenerate diffusion. For first-order equations, Davini and
Siconolfi~\cite{DaviniSiconolfi2009} treated quasiconvex Hamiltonians in one
dimension. Armstrong and Souganidis~\cite{ArmstrongSouganidis2013} treated
quasiconvex Hamiltonians in arbitrary dimension under an additional assumption.
Gao~\cite[Section~2]{Gao2016Strain} removed this assumption.

In one dimension, Armstrong, Tran, and Yu~\cite{ArmstrongTranYu2016} proved homogenization for first-order Hamilton--Jacobi equations with possibly nonconvex Hamiltonians of the form $H(p)+V(x,\omega)$, for every continuous coercive $H$ and every bounded, uniformly continuous potential $V$ that is stationary under an ergodic translation group. Gao~\cite[Theorem~1.1]{Gao2016} extended this result to general coercive Hamiltonians in one dimension.

In higher dimensions, Armstrong, Tran, and Yu~\cite{ArmstrongTranYu2015}
proved homogenization for $(|p|^2-1)^2-V(x,\omega)$ by using subproblems with
convex sublevel sets. Qian, Tran, and Yu~\cite{QianTranYu2018}
extended this approach to Hamiltonians of the form $\varphi(|p|)-V(x,\omega)$
with several wells under assumption (H6) of their paper. 

In two dimensions,
Ziliotto~\cite{Ziliotto2017} constructed a coercive nonconvex first-order
equation that does not homogenize. Feldman and Souganidis~\cite{FS} showed
how to construct such examples from a strict saddle point in dimensions
$d\geq2$. Feldman, Fermanian, and Ziliotto~\cite{FFZ} proved a nonhomogenization result for viscous equations with globally Lipschitz coercive Hamiltonians. Thus, positive diffusion alone does not imply homogenization without a convexity condition of Hamiltonian.

For one-dimensional viscous equations, Davini and Kosygina~\cite{DaviniKosygina2017,DaviniKosygina2022}
proved homogenization for several classes of nonconvex Hamiltonians.
Davini~\cite{Davini2024JCA,Davini2025} treated quasiconvex Hamiltonians
with possibly degenerate diffusion. Davini~\cite{Davini2026Nondegenerate} and, independently, Kosygina and Yilmaz~\cite{KosyginaYilmaz2025} proved homogenization for general nonconvex Hamiltonians with everywhere positive diffusion. Their results do not
require a uniform positive lower bound. Kosygina and Yilmaz~\cite{KY} gave an example showing that viscous
homogenization need not preserve quasiconvexity. Their example motivated
our counterexample.

The two tables summarize these results under the standard growth and
regularity assumptions. In the first table, $a>0$ means pointwise positivity
without a uniform positive lower bound. The degenerate column allows $a$ to
vanish.

\begin{table}[htbp]
\centering
\footnotesize
\renewcommand{\arraystretch}{1.35}
\setlength{\tabcolsep}{4pt}
\begin{tabular}{p{2.25cm}p{3.55cm}p{3.80cm}p{4.20cm}}
\hline
$H(x,\cdot,\omega)$
& \multicolumn{1}{c}{inviscid, $a\equiv0$}
& \multicolumn{1}{c}{viscous, $a>0$}
& \multicolumn{1}{c}{degenerate viscous, $a\geq0$}\\
\hline
convex
& Yes: \cite{Souganidis1999,RezakhanlouTarver2000}.
& Yes: \cite{LionsSouganidis2005,KRV2006,ArmstrongTran2014}.
& Yes: \cite{LionsSouganidis2005,ArmstrongTran2014}.\\
quasiconvex
& Yes: \cite{DaviniSiconolfi2009,ArmstrongSouganidis2013,Gao2016Strain,Gao2016}; Theorem~\ref{one:thm:main}.
& Yes: \cite{KosyginaYilmaz2025,Davini2026Nondegenerate}; restricted classes: \cite{Davini2024JCA,Davini2025}.
& Yes: Theorem~\ref{one:thm:main}; restricted classes: \cite{Davini2024JCA,Davini2025}.\\
general superlinear
& Yes: \cite{Gao2016}; Hamiltonians of separable form: \cite{ArmstrongTranYu2016}; Theorem~\ref{one:thm:main}.
& Yes: \cite{KosyginaYilmaz2025,Davini2026Nondegenerate}.
& Yes: Theorem~\ref{one:thm:main}.\\
\hline
\end{tabular}
\caption{Stochastic homogenization in dimension $d=1$. Each entry gives references for the stated class; the last entry is proved in this paper.}
\label{table:known-one-d}
\end{table}

\begin{table}[htbp]
\centering
\footnotesize
\renewcommand{\arraystretch}{1.35}
\setlength{\tabcolsep}{5pt}
\begin{tabular}{p{3.05cm}p{5.20cm}p{6.20cm}}
\hline
$H(x,\cdot,\omega)$
& \multicolumn{1}{c}{inviscid}
& \multicolumn{1}{c}{viscous, including degenerate diffusion}\\
\hline
convex
& Yes: \cite{Souganidis1999,RezakhanlouTarver2000}.
& Yes: \cite{LionsSouganidis2005,KRV2006,ArmstrongTran2014}; the general degenerate class is covered by \cite{ArmstrongTran2014}.\\
quasiconvex
& Yes: \cite{ArmstrongSouganidis2013,Gao2016Strain}.
& Not always: Theorem~\ref{high:thm:main}.\\
general superlinear
& Not always: \cite{FS}. Homogenization holds for $(|p|^2-1)^2-V$~\cite{ArmstrongTranYu2015} and for certain $\varphi(|p|)-V$ with finitely many wells~\cite{QianTranYu2018}.& Not always: Theorem~\ref{high:thm:main}; for an earlier coercive viscous counterexample, see \cite{FFZ}.\\
\hline
\end{tabular}
\caption{Stochastic homogenization in dimensions $d\geq2$. ``Not always'' means that a counterexample with stationary coefficients under a measure-preserving ergodic translation group is known; the quasiconvex viscous counterexample is proved in this paper.}
\label{table:known-high-d}
\end{table}

Under the measure-preserving ergodic translation groups described above,
we prove homogenization in one dimension for stationary superlinear
Hamiltonians without convexity even when the diffusion may vanish; see Proposition~\ref{general:thm:stability} and Theorem~\ref{one:thm:main} below.
In every dimension $d\geq2$, we construct a stationary, pointwise quasiconvex
Hamiltonian that homogenizes without diffusion but not with a fixed positive
constant diffusion; see Theorem \ref{high:thm:main} below.
Theorem~\ref{high:thm:main} therefore answers the quasiconvex viscous
question in Table~\ref{table:known-high-d}. The counterexample constructed by Feldman, Fermanian, and Ziliotto in \cite{FFZ} has a globally Lipschitz coercive Hamiltonian.
On the positive side, Proposition~\ref{general:cor:finite-hyperplanes} establishes stochastic homogenization for superlinear Hamiltonians consisting of finitely many convex branches separated by parallel hyperplanes in momentum space, under suitable compatibility conditions along the interfaces.

\subsection{Main results}

We first prove stability with respect to the diffusion matrix.

\begin{proposition}
\label{general:thm:stability}
Let $d\geq1$ and assume \textup{(H1)}--\textup{(H2)}. Let $\sigma$ and
$\sigma'$ satisfy \textup{(A)} with the same $\kappa$. For $p\in\R^d$,
let $u_p^\eps$ and $u_p^{\prime\eps}$ solve \eqref{eq:global} with
initial datum $p\cdot x$ and diffusion matrices $\sigma\sigma^T$ and
$\sigma'\sigma'^T$, respectively. For every $R>0$ there is a constant
$C_R=C_R(d,R,\kappa,\alpha_0,\alpha_1,\gamma)$ such that, for every
$\eps>0$ and $\omega\in\Omega$,
\begin{equation}\label{general:eq:scaled-stability}
 \sup_{x\in\R^d}|u_p^\eps(x,t,\omega)-u_p^{\prime\eps}(x,t,\omega)|
 \leq C_Rt\|\sigma-\sigma'\|_\infty
 \qquad(|p|\leq R,
 \ t\geq0).
\end{equation}
Here $\|\sigma-\sigma'\|_\infty$ is the supremum of the Frobenius norm
over $(x,\omega)\in\R^d\times\Omega$. Consequently:
\begin{enumerate}[label=\textup{(\roman*)}]
\item If both equations homogenize, with effective Hamiltonians
$\Hbar$ and $\Hbar'$, then
\[
 \sup_{|p|\leq R}|\Hbar(p)-\Hbar'(p)|
 \leq C_R\|\sigma-\sigma'\|_\infty.
\]
\item Let $\sigma_n$ satisfy \textup{(A)} with the same $\kappa$, assume
$\|\sigma_n-\sigma\|_\infty\to0$, and suppose that the equation with
$(\sigma_n\sigma_n^T,H)$ homogenizes for every $n$. Then the equation
with $(\sigma\sigma^T,H)$ also homogenizes, and its effective Hamiltonian
is the locally uniform limit of the effective Hamiltonians $\Hbar_n$.
\end{enumerate}
\end{proposition}

For completeness, we prove Proposition~\ref{general:thm:stability} by the standard doubling-of-variables argument. See Jakobsen and Karlsen~\cite{JakobsenKarlsen2002} for general continuous-dependence estimates. Our proof gives the dependence of $C_R$ on the spatial continuity bound in (H2).

For $d=1$ and $0\leq\delta\leq1$, put
$a_\delta=(1-\delta)a+\delta$, and let $u^{\eps,\delta}$ solve
\eqref{eq:global} with $A=a_\delta$. For $\delta>0$, its effective
Hamiltonian $\Hbar_\delta$ exists by Davini~\cite{Davini2026Nondegenerate}
and independently by Kosygina and Yilmaz~\cite{KosyginaYilmaz2025}.
Combining Proposition~\ref{general:thm:stability} with these results gives the following theorem.

\begin{result}[One-dimensional homogenization]\label{one:thm:main}
Let $d=1$, write $A=a$, and assume \textup{(A)}, \textup{(H1)}, and
\textup{(H2)}. Then
there is a deterministic continuous coercive function
$\Hbar_0:\R\to\R$ such that, for almost every $\omega$ and every
$g\in\mathrm{UC}(\R)$, $u^{\eps,0}$ converges locally uniformly on
$\R\times[0,\infty)$ to the unique viscosity solution of
\begin{equation}\label{one:limitpde}
 \begin{cases}
 \partial_t\bar u+\Hbar_0(\partial_x\bar u)=0 &\text{in }\R^d\times(0,\infty),\\
 \bar u(x,0)=g(x)&\text{on }\R^d.
 \end{cases}
\end{equation}
Also, for every $R>0$ there is $C_R>0$ such that
\begin{equation}\label{one:Heffrate}
 \sup_{|\theta|\leq R}
 |\Hbar_\delta(\theta)-\Hbar_0(\theta)|
 \leq C_R\sqrt\delta,
 \qquad 0<\delta\leq1.
\end{equation}
\end{result}

Note that if $a>0$, then the result was already covered by
\cite{Davini2026Nondegenerate,KosyginaYilmaz2025}, but the degenerate case is new as far as the author knows. Together with Theorem~\ref{high:thm:main}, this gives
the missing conclusions in the two tables under the stated growth and
regularity assumptions.

We also give a separate positive result in higher dimensions for finitely
many convex branches separated by parallel hyperplanes in momentum space;
see Proposition~\ref{general:cor:finite-hyperplanes}. The branches agree
on each interface, and their common value does not change when $x$ is
translated in the direction perpendicular to the interfaces. If the
gradient of the affine initial datum lies between two adjacent interfaces,
then the solution's gradient remains between them. The proof extends the
one-dimensional branch argument of Davini and
Kosygina~\cite{DaviniKosygina2017}.

In contrast, homogenization of the inviscid equation need not persist
after adding a positive constant diffusion, even for a quasiconvex
Hamiltonian. Recall that $K:\R^d\to\R$ is quasiconvex if
$K(\theta p+(1-\theta)q)\leq\max\{K(p),K(q)\}$ for $\theta\in[0,1]$;
equivalently, every sublevel set of $K$ is convex.

\begin{result}[Higher-dimensional nonhomogenization]\label{high:thm:main}
For every $d\geq2$, there are an integer $N\geq d$, the constant diffusion
coefficient $a=N^{-1}>0$, and a Hamiltonian
\[
 H_N:\R^d_x\times\R^d_p\times\Omega\to\R
\]
that is stationary with respect to a measure-preserving ergodic translation
group $(\tau_y)_{y\in\R^d}$ on $(\Omega,\mathcal F,\Pp)$, with the following
properties.
\begin{enumerate}[label=\textup{(\roman*)}]
\item For every $(x,\omega)$, the function $p\mapsto H_N(x,p,\omega)$ is
quasiconvex and of class $C^2$.
\item The Hamiltonian $H_N$ satisfies the growth and continuity bounds in \textup{(H1)} and \textup{(H2)}, for some $\gamma>1$ and possibly different constants.
\item Let $u^\eps$ solve
\begin{equation}\label{high:eq:eps-pde}
 \partial_tu^\eps-\eps a\Delta u^\eps
 +H_N(x/\eps,Du^\eps,\omega)=0
 \quad\text{in }\R^d\times(0,\infty),\qquad u^\eps(x,0,\omega)=0.
\end{equation}
There are constants $c_-<c_+$ such that almost surely
\begin{equation}\label{high:eq:separation}
 \liminf_{\eps\downarrow0}u^\eps(0,1,\omega)
 \leq c_-<c_+\leq\limsup_{\eps\downarrow0}u^\eps(0,1,\omega).
\end{equation}
\end{enumerate}
On the other hand, the inviscid equation with the same $H_N$ homogenizes.
\end{result}

The inviscid assertion follows from Armstrong and
Souganidis~\cite{ArmstrongSouganidis2013}, with the additional assumption
removed by Gao~\cite[Section~2]{Gao2016Strain}. The construction combines the
periodic loss of quasiconvexity in Kosygina and Yilmaz~\cite{KY} with the
random medium which is studied in Feldman and Souganidis~\cite{FS}. The periodic problem
creates a strict saddle in the effective Hamiltonian; periodic correctors
then transfer the random super- and subsolutions to the original viscous
equation. A short but more detailed explanation is given in
Section~\ref{high:sec:outline} before the proof.

Section~\ref{one:sec} is devoted to proving Proposition~\ref{general:thm:stability},
Theorem~\ref{one:thm:main}, and the result for parallel interfaces.
Section~\ref{high:sec} gives the outline and proof of the counterexample.

\section{Diffusion stability and homogenization}
\label{one:sec}

\subsection{Well-posedness and uniform gradient bounds}

We work in any dimension $d\geq1$ under (A), (H1), and (H2). All
estimates in this section hold for each fixed $\omega$, so we omit
$\omega$ when no confusion is possible.

\begin{definition}\label{def:solution-class}
For $d\geq1$, let $\mathcal K_*$ be the class of continuous functions
$z:\R^d\times[0,\infty)\to\R$ such that, for some
$f\in\mathrm{UC}(\R^d)$, the difference $z(x,t)-f(x)$ is bounded on
$\R^d\times[0,T]$ for every $T>0$, and such that for every $h>0$ there is
$M_h>0$ satisfying
\[
 |z(x,t)-z(x,0)|\leq h+M_ht
 \qquad(x\in\R^d,\ t\geq0).
\]
\end{definition}

\begin{lemma}
\label{one:lem:wellposed-uc}
For every fixed $\omega$ and $g\in\mathrm{UC}(\R^d)$, the problem
\[
 u_t-\operatorname{tr}(A(x)D^2u)+H(x,Du)=0,\qquad u(x,0)=g(x),
\]
has a unique solution in $\mathcal K_*$. It is uniformly continuous in
space and time. Solutions with initial data $g_1,g_2$ satisfy
\[
 \sup_{x\in\R^d}|u_1(x,t)-u_2(x,t)|\leq\|g_1-g_2\|_\infty
 \qquad(t\geq0)
\]
whenever the right-hand side is finite.
\end{lemma}

\begin{proof}
The growth and continuity assumptions place $H$ in the class of
\cite[Definition 2.6]{DaviniKosygina2017}, and (A) gives a bounded
Lipschitz diffusion square root. The assertion, including unbounded
uniformly continuous data, follows from
\cite[Proposition 2.7 and Theorem 2.8]{DaviniKosygina2017}.
\end{proof}

For $p\in\R^d$, let $U_p$ solve
\begin{equation}\label{one:generalunscaled}
 (U_p)_t-\operatorname{tr}(A(x)D^2U_p)+H(x,DU_p)=0,
 \qquad U_p(x,0)=p\cdot x.
\end{equation}

\begin{proposition}[Uniform gradient bound]\label{one:prop:commonLR}
For every $R>0$ there is a deterministic constant $L_R>0$,
depending only on $d,R,\kappa,\alpha_0,\alpha_1,\gamma$, such that
\begin{equation}\label{one:uniformgradient}
 |U_p(x,t)-U_p(y,t)|\leq L_R|x-y|
 \qquad(|p|\leq R,\ t\geq0).
\end{equation}
The same $L_R$ works for every diffusion square root satisfying (A). Also, with
$K_R=\max\{\alpha_1(R^\gamma+1),1/\alpha_0\}$,
\begin{equation}\label{one:affinebarrier}
 |U_p(x,t)-p\cdot x|\leq K_Rt,\qquad
 |U_p(x,t)-U_p(x,s)|\leq K_R|t-s|.
\end{equation}
\end{proposition}

\begin{proof}
Set $v=U_p-p\cdot x$ and $H_p(x,q)=H(x,p+q)$. The equation for $v$
has zero initial datum. For $|p|\leq R$, the inequalities
\[
 |p+q|^\gamma\geq2^{1-\gamma}|q|^\gamma-R^\gamma,
 \qquad
 |p+q|^\gamma\leq2^{\gamma-1}(|q|^\gamma+R^\gamma)
\]
and (H1)--(H2) give uniform superlinear growth and the continuity bounds in (H2) for $H_p$, with constants depending only on $R,\alpha_0,
\alpha_1,\gamma$. Thus \cite[Theorem 3.2]{Davini2019} applies to the
zero datum and gives a bounded uniformly continuous, spatially Lipschitz
solution on every finite time interval.

The functions $\pm K_Rt$ are super- and subsolutions for $v$.
The comparison principle gives $|v(x,t)|\leq K_Rt$. Time translation and contraction
then give $|v(x,t+s)-v(x,t)|\leq K_Rs$. Fix $z\in\R^d$ and $T>0$. Applying the local gradient estimate
\cite[Proposition 1.6]{Davini2019} to $v$ on $B_2(z)$ gives
\[
 \|Dv(\cdot,t)\|_{L^\infty(B_1(z))}\leq C_R
 \qquad(0<t<T),
\]
where $C_R=C_R(d,R,\kappa,\alpha_0,\alpha_1,\gamma)$. The constants in
(A), (H1), and (H2), as well as $K_R$ in $v_t\geq-K_R$, are independent
of $z$ and $T$, so $C_R$ is also independent of $z$ and $T$. Since $z$
and $T$ are arbitrary, $\|Dv(\cdot,t)\|_{L^\infty(\R^d)}\leq C_R$
for every $t>0$. Then $DU_p=Dv+p$ and $|p|\leq R$ give
\eqref{one:uniformgradient} with $L_R=C_R+R$.
\end{proof}

\subsection{Proof of the diffusion stability proposition}

We prove the estimate at the unit spatial scale first. 

\begin{lemma}\label{one:lem:stability}
Let $A_i=\sigma_i\sigma_i^T$, $i=1,2$, where $\sigma_1,\sigma_2$
satisfy (A) with the same $\kappa$, and let $U_i$ solve
\eqref{one:generalunscaled} with diffusion $A_i$ and the same initial
datum $p\cdot x$. Then
\begin{equation}\label{one:semigroupstability}
 \sup_{x\in\R^d}|U_1(x,t)-U_2(x,t)|
 \leq C_Rt\|\sigma_1-\sigma_2\|_\infty
 \qquad(t\geq0,\ |p|\leq R),
\end{equation}
where $C_R$ depends only on $d,R,\kappa,\alpha_0,\alpha_1,\gamma$.
\end{lemma}

\begin{proof}
Fix $|p|\leq R$, write $L=L_R+2R$ and
$\delta=\|\sigma_1-\sigma_2\|_\infty$, and use
Proposition~\ref{one:prop:commonLR} for both solutions. Uniqueness
settles $\delta=0$, so assume $\delta>0$.

\emph{Step 1. Localization.} Fix $\alpha>0$, $t_0>0$, $T>t_0$,
$\eta>0$, and $\lambda>0$. For $0<\beta<1$, maximize
\[
 U_1(x,s)-U_2(y,s)-p\cdot(x-y)-\frac\alpha2|x-y|^2
 -\beta(\langle x\rangle+\langle y\rangle)-\lambda s-\frac\eta{T-s},
\]
over $\R^d\times\R^d\times[0,T)$, where
$\langle x\rangle=\sqrt{1+|x|^2}$. By \eqref{one:affinebarrier}, the
maximum is attained. At a maximizing point $(x,y,s)$, comparison with
$(y,y,s)$, together with $|p|\leq R$, gives
\begin{equation}\label{one:xypbound}
 |x-y|\leq\frac{2(L+\beta)}\alpha,\qquad
 q=p+\alpha(x-y),\qquad |q|\leq2(L+\beta).
\end{equation}
The two test gradients are
$q_1=q+\beta D\langle x\rangle$ and
$q_2=q-\beta D\langle y\rangle$. Hence $|q_i|\leq2L+3\beta$ and
$|q_1-q_2|\leq2\beta$.

\emph{Step 2. The maximum is at time zero.} Suppose $s>0$. Apply Ishii's lemma in \cite{CIL1992}, with matrix parameter $1/\alpha$. The uniform Lipschitz bound in time verifies the required bound on the
time components of the semijets.
Let $I_d$ be the $d\times d$ identity matrix.
Writing $M=\left(\begin{smallmatrix}I_d&-I_d\\-I_d&I_d\end{smallmatrix}\right)$,
we obtain jets with spatial matrices $X,Y$ such that
\begin{equation}\label{one:Ishiimatrix}
 \begin{pmatrix}X&0\\0&-Y\end{pmatrix}
 \leq3\alpha M+(5\beta+\beta^2/\alpha)I_{2d}.
\end{equation}
Indeed, the Hessian of the penalty function is $\alpha M+\beta D$, where
$D=\operatorname{diag}(D^2\langle x\rangle,D^2\langle y\rangle)$,
$\|D\|\leq1$, and $M^2=2M$.
Test \eqref{one:Ishiimatrix} against
$(\sigma_1(x)e_j,\sigma_2(y)e_j)$ and sum over $j=1,\ldots,d$.
Since $|\sigma_i|\leq1$, this gives
\begin{align}
 \operatorname{tr}(A_1(x)X)-\operatorname{tr}(A_2(y)Y)
 &\leq3\alpha|\sigma_1(x)-\sigma_2(y)|^2
       +2(5\beta+\beta^2/\alpha)\notag\\
 &\leq6\alpha\delta^2+
       \frac{24\kappa^2(L+\beta)^2}\alpha
       +2(5\beta+\beta^2/\alpha).
 \label{one:diffusionestimate}
\end{align}
Also, (H2) and \eqref{one:xypbound} give
\[
 |H(x,q_1)-H(y,q_2)|\leq\alpha_1\left(
 2\beta(4L+6\beta+1)^{\gamma-1}
 +((2L+3\beta)^\gamma+1)\frac{2(L+\beta)}\alpha\right).
\]
Subtracting the viscosity inequalities for $U_1$ and $U_2$ yields
\[
 \lambda+\frac\eta{(T-s)^2}
 \leq\operatorname{tr}(A_1(x)X)-\operatorname{tr}(A_2(y)Y)
      +H(y,q_2)-H(x,q_1).
\]
Set $B_R=24\kappa^2L^2+2\alpha_1((2L)^\gamma+1)L$. For fixed
$\alpha$ the upper bound tends to $6\alpha\delta^2+B_R/\alpha$ as
$\beta\downarrow0$. Thus, if $\lambda>6\alpha\delta^2+B_R/\alpha$,
every maximum is at time zero for all sufficiently small $\beta$.

\emph{Step 3. Optimization.} Compare any fixed $(x,y,t_0)$ with the
maximum at $s=0$, let $\beta\downarrow0$ and then $\eta\downarrow0$,
and decrease $\lambda$ to $6\alpha\delta^2+B_R/\alpha$. Since both
initial data equal $p\cdot x$, the affine term cancels at time zero, giving
\[
 U_1(x,t_0)-U_2(y,t_0)-p\cdot(x-y)-\frac\alpha2|x-y|^2
 \leq t_0\left(6\alpha\delta^2+\frac{B_R}\alpha\right).
\]
Set $y=x$, interchange the solutions, and choose $\alpha=\delta^{-1}$.
Then
\[
 \sup_x|U_1(x,t)-U_2(x,t)|
 \leq(6+B_R)t\delta,
\]
which proves \eqref{one:semigroupstability}.
\end{proof}
\begin{proof}[Proof of Proposition~\ref{general:thm:stability}]
The scaling identity
$u_p^\eps(x,t)=\eps U_p(x/\eps,t/\eps)$ and
Lemma~\ref{one:lem:stability} give
\eqref{general:eq:scaled-stability}. If both equations homogenize,
let $\eps\downarrow0$ at $(x,t)=(0,1)$ to obtain part~\textup{(i)}.

For part~\textup{(ii)}, the estimate in part~\textup{(i)} makes
$(\Hbar_n)$ locally uniformly Cauchy. Let $\Hbar$ be its limit. Comparison
with the affine barriers from (H1) gives
\begin{equation}\label{one:uniformcoercivity}
 \alpha_0|p|^\gamma-\frac1{\alpha_0}
 \leq\Hbar_n(p)\leq\alpha_1(|p|^\gamma+1).
\end{equation}
Thus $\Hbar$ is continuous and coercive. For each $n\geq1$, let
$u_{p,n}^\eps$ solve \eqref{eq:global} with diffusion matrix
$\sigma_n\sigma_n^T$ and initial datum $p\cdot x$. By the assumed
homogenization, choose $\Omega_n\in\mathcal F$ with $\Pp(\Omega_n)=1$
such that, for every $\omega\in\Omega_n$ and every $p\in\R^d$,
\[
 u_{p,n}^\eps(x,t,\omega)\longrightarrow p\cdot x-t\Hbar_n(p)
 \quad\text{as }\eps\downarrow0,
\]
locally uniformly on $\R^d\times[0,\infty)$. Define
\[
 \Omega_*:=\bigcap_{n=1}^{\infty}\Omega_n.
\]
Then $\Omega_*\in\mathcal F$ and $\Pp(\Omega_*)=1$. Fix
$\omega\in\Omega_*$, $p\in\R^d$, $R\geq|p|$, and
$Q=\overline{B_M(0)}\times[0,T]$. Then
\begin{align*}
 \sup_Q|u_p^\eps-(p\cdot x-t\Hbar(p))|
 \leq{}&C_RT\|\sigma_n-\sigma\|_\infty\\
 &+\sup_Q|u_{p,n}^\eps-(p\cdot x-t\Hbar_n(p))|
   +T|\Hbar_n(p)-\Hbar(p)|.
\end{align*}
First let $\eps\downarrow0$ with $n$ fixed, and then let $n\to\infty$.
This proves convergence for every $p$ on the same event. By
Lemma~\ref{one:lem:wellposed-uc} and
Proposition~\ref{one:prop:commonLR}, the well-posedness and Lipschitz
hypotheses of \cite[Theorem 3.1]{DaviniKosygina2017} hold. That theorem
extends convergence to every $g\in\mathrm{UC}(\R^d)$, including
unbounded data, on the same event.
\end{proof}

\subsection{One-dimensional homogenization}

For $d=1$, write $A=a$ and $a_\delta=(1-\delta)a+\delta$,
$0\leq\delta\leq1$. Thus $u^{\eps,\delta}$ solves
\begin{equation}\label{one:micro}
 \partial_tu^{\eps,\delta}
 -\eps a_\delta(x/\eps,\omega)\partial^2_{xx}u^{\eps,\delta}
 +H(x/\eps,\partial_xu^{\eps,\delta},\omega)=0,
 \qquad u^{\eps,\delta}(x,0,\omega)=g(x).
\end{equation}

\begin{proof}[Proof of Theorem~\ref{one:thm:main}]
For $\delta>0$, $\delta\leq a_\delta\leq1$. The function
$r\mapsto\sqrt{(1-\delta)r^2+\delta}$ is $\sqrt{1-\delta}$-Lipschitz
on $[0,\infty)$, so $\sqrt{a_\delta}$ has the same Lipschitz bound
$\kappa$ as $\sqrt a$. The equation therefore homogenizes by
\cite[Theorem 2.1 and Corollary 2.2]{KosyginaYilmaz2025}, or
independently by \cite[Theorem 2.2]{Davini2026Nondegenerate}.
Their right-hand-side convention is converted to ours by $u\mapsto-u$
and $p\mapsto-p$; the growth and regularity assumptions are unchanged.
Let $\Hbar_\delta$ be the effective Hamiltonian.

Since $0\leq a_\delta-a=\delta(1-a)\leq\delta$,
\[
 \|\sqrt{a_\delta}-\sqrt a\|_\infty\leq\sqrt\delta.
\]
Apply Proposition~\ref{general:thm:stability}\textup{(ii)} along
$\delta_n=1/n$. This proves homogenization for $a$ and gives a continuous
coercive effective Hamiltonian $\Hbar_0$ on a event of probability one
for every uniformly continuous initial datum. Now
Proposition~\ref{general:thm:stability}\textup{(i)} gives
\eqref{one:Heffrate} for every $0<\delta\leq1$.
\end{proof}

\subsection{Hamiltonians with finitely many parallel interfaces}

The next proposition proves homogenization in higher dimensions for
Hamiltonians with finitely many parallel interfaces in momentum space. We use the argument of Davini and Kosygina
\cite{DaviniKosygina2017}.

\begin{proposition}\label{general:cor:finite-hyperplanes}
Let $d\geq2$, and fix $e\in\mathbb S^{d-1}$ and
$r_1<\cdots<r_m$. Set $P_e=I_d-e\otimes e$ and
\[
 \mathcal S_0=\{p:p\cdot e\leq r_1\},\qquad
 \mathcal S_j=\{p:r_j\leq p\cdot e\leq r_{j+1}\}\quad(1\leq j<m),
 \qquad \mathcal S_m=\{p:p\cdot e\geq r_m\}.
\]
For $j=0,\ldots,m$, let
$H_j:\R^d\times\R^d\times\Omega\to\R$ be jointly measurable, stationary
with respect to the same measure-preserving ergodic translation group,
and convex in $p$. Assume that the
$H_j$ satisfy the $d$-dimensional versions of \textup{(H1)}--\textup{(H2)}
with common constants. Assume also that they are $C^2$ in $(x,p)$ and that,
for every $R>0$, their derivatives up to order two are bounded on
$\R^d\times B_R$, uniformly in $\omega$.

Define $H$ by
\[
 H(x,p,\omega)=H_j(x,p,\omega)\qquad\text{for }p\in\mathcal S_j.
\]
By finiteness and the common bounds, $H$ satisfies the $d$-dimensional
versions of \textup{(H1)}--\textup{(H2)}, with possibly different constants.
Assume that this definition is consistent on every interface and, more
precisely, that for each $i=1,\ldots,m$ there is a function $K_i$ such that
\begin{equation}\label{general:eq:interface}
 H_{i-1}(x,p_\perp+r_i e,\omega)
 =H_i(x,p_\perp+r_i e,\omega)
 =K_i(P_ex,p_\perp,\omega)
 \quad\text{for }p_\perp\in e^\perp.
\end{equation}
Then the solutions of
\begin{equation}\label{general:eq:finite-hyperplanes}
 u_t^\eps-\eps\Delta u^\eps
 +H(x/\eps,Du^\eps,\omega)=0,
 \qquad u^\eps(\cdot,0)=g\in\mathrm{UC}(\R^d),
\end{equation}
homogenize almost surely. If $\Hbar_j$ is the effective Hamiltonian of the
convex branch $H_j$, then the effective Hamiltonian of $H$ is
\begin{equation}\label{general:eq:piecewise-effective}
 \Hbar(p)=\Hbar_j(p)\qquad\text{for }p\in\mathcal S_j.
\end{equation}
In particular, the adjacent functions in \eqref{general:eq:piecewise-effective}
agree on each interface $\{p:p\cdot e=r_i\}$.
\end{proposition}

\begin{proof}
By \cite{DaviniKosygina2017},
the Cauchy problems with $H$ and $H_j$ are well posed in
$\mathcal K_*$ for every uniformly continuous initial datum, including
unbounded data, and satisfy the comparison principle. This holds also
for every fixed $\eps>0$.

Fix $\omega$, a branch $j$, and a slope $p$. Let $U_{j,p}$ have
initial value $p\cdot x$, and set $v=U_{j,p}-p\cdot x$. Then
\[
 v_t-\Delta v+H_j(x,p+Dv,\omega)=0,\qquad v(\cdot,0)=0.
\]
The shifted Hamiltonians satisfy the hypotheses of
\cite[Theorem 3.2]{Davini2019}, uniformly for $|p|\leq R$. Together with the parameter dependence in
\cite[Remark 2.9]{DaviniKosygina2017}, this gives
\[
 \|DU_{j,p}(\cdot,t)\|_\infty\leq L_R\qquad(t\geq0,\ |p|\leq R),
\]
uniformly in $j$ and $\omega$. Since the identity diffusion satisfies
\textup{(A1)}--\textup{(A4)} of \cite[Theorem 2.3]{Davini2019} and the
zero datum is smooth and bounded, that theorem and uniqueness give
$v\in C^{1,2}$ at positive times, with bounded $Dv$ and $v_t$ on finite
time intervals.
Since $H_j(x,p+Dv,\omega)$ is bounded, the heat equation formula with
zero initial datum gives
\[
 v(\cdot,t)=-\int_0^t e^{(t-s)\Delta}
 H_j(\cdot,p+Dv(\cdot,s),\omega)\,ds,
 \qquad \|Dv(\cdot,t)\|_\infty\leq C_R\sqrt t.
\]
The last estimate uses $\|D\Gamma_s\|_1=C_ds^{-1/2}$ and proves the
uniform convergence $DU_{j,p}(\cdot,t)\to p$ as $t\downarrow0$.

For completeness, the regularity needed to differentiate the equation
uses only the stated $C^2$ branch assumptions. On compact positive-time
cylinders, parabolic interpolation gives a $1/2$ time modulus for $Dv$,
so $f=-H_j(x,p+Dv,\omega)$ is parabolically H\"older continuous.
Local smoothing and the interior estimate
\cite[Theorem 5, p.~23, (2.112)]{Picard2019Parabolic} give
$v\in C^{2+\beta,1+\beta/2}$ locally for $\beta=1/2$.
The bounded second derivatives of $H_j$ on the bounded momentum range
make $D_xf$ parabolically H\"older continuous as well. The derivative
estimate \cite[Theorem 6, pp.~25--26]{Picard2019Parabolic}, applied with
$k=1$, yields $Dv\in C^{2+\alpha,1+\alpha/2}$ locally for some
$0<\alpha<\beta$. Thus the differentiated equation is classical at
positive times.

Assume now that $p\in\mathcal S_j$, and set $q=e\cdot DU_{j,p}$.
The uniform convergence of $DU_{j,p}(\cdot,t)$ to $p$ as $t\downarrow0$
gives $q(x,0)=e\cdot p$. Differentiating the equation yields
\begin{equation}\label{general:eq:normal-derivative}
 q_t-\Delta q+D_pH_j(x,DU_{j,p},\omega)\cdot Dq
     +e\cdot D_xH_j(x,DU_{j,p},\omega)=0.
\end{equation}
For each finite interface $r_i$ bounding $\mathcal S_j$,
\eqref{general:eq:interface} gives
$e\cdot D_xH_j(x,p_\perp+r_i e,\omega)=0$.
Consequently $w_i=q-r_i$ satisfies
\[
 (w_i)_t-\Delta w_i+B\cdot Dw_i+c_iw_i=0,\qquad
 B=D_pH_j(x,DU_{j,p},\omega),
\]
where
\[
 c_i=\int_0^1 e^T D^2_{xp}H_j
 \bigl(x,P_eDU_{j,p}+(r_i+s w_i)e,\omega\bigr)e\,ds.
\]
The gradient and derivative bounds make $B,c_i,w_i$ bounded. The vector
$P_eDU_{j,p}+(r_i+s w_i)e$ is also bounded for $0\leq s\leq1$.
For $1\leq j<m$, the assumption $p\in\mathcal S_j$ gives
\[
 q(x,0)-r_j=e\cdot p-r_j\geq0,\qquad
 q(x,0)-r_{j+1}=e\cdot p-r_{j+1}\leq0.
\]
By the comparison principle for bounded solutions of the linear
parabolic equation above, $w_j=q-r_j$ remains nonnegative and
$w_{j+1}=q-r_{j+1}$ remains nonpositive. Thus
\begin{equation}\label{general:eq:slab-invariance}
 r_j\leq e\cdot DU_{j,p}(x,t)\leq r_{j+1}
 \qquad(x\in\R^d,\ t\geq0).
\end{equation}
For $p\in\mathcal S_0$ the same comparison gives $q\leq r_1$, and for
$p\in\mathcal S_m$ it gives $q\geq r_m$.
Thus, whenever $p\in\mathcal S_j$, $U_{j,p}$ also solves the equation
with $H$. Uniqueness shows that it equals the solution for $H$ with the
same initial datum. If $p\cdot e=r_i$, the same comparison gives $q\equiv r_i$; the adjacent
branch solutions coincide by \eqref{general:eq:interface} and uniqueness.

Set $H_{j,p}(x,q,\omega)=H_j(x,p+q,\omega)$.
Let $u_{j,p}^\eps(x,t):=\eps U_{j,p}(x/\eps,t/\eps)$.
Write $\Hbar_j$ for the effective
Hamiltonian. The approximate cell equations for $H_{j,p}$ at zero and
$H_j$ at $p$ are identical, so $\overline H_{j,p}(0)=\Hbar_j(p)$. Applying \cite[Theorem 1]{ArmstrongTran2014} to
$u_{j,p}^\eps-p\cdot x$, whose initial datum is zero, therefore yields
\[
 u_{j,p}^\eps(x,t)\longrightarrow p\cdot x-t\Hbar_j(p).
\]
Intersect these events over rational $p$ and the finitely many branches,
together with the events in \cite[Proposition 4.4]{ArmstrongTran2014} for convergence of the approximate cell equations at every momentum.
This intersection has probability one.

The scaling preserves the bound $L_R$. The continuity bound for $H_j$ in $p$ on $B_{L_R+2R}$ and comparison
with $u_{j,p}^\eps+(p'-p)\cdot x\pm D_R|p'-p|t$ give
\[
 \bigl|u_{j,p'}^\eps(x,t)-u_{j,p}^\eps(x,t)-(p'-p)\cdot x\bigr|
 \leq D_Rt|p'-p|\qquad(|p|,|p'|\leq R).
\]
Rational approximation and continuity of $\Hbar_j$ extend this locally
uniform convergence to every $p\in\R^d$ on the same event.
Let $u_p^\eps$ be the solution of \eqref{general:eq:finite-hyperplanes}
with initial datum $p\cdot x$.
\[
 u_p^\eps=u_{j,p}^\eps
 \longrightarrow p\cdot x-t\Hbar_j(p)
 \qquad(p\in\mathcal S_j),
\]
locally uniformly on $\R^d\times[0,\infty)$.
Consequently, the adjacent effective Hamiltonians agree on each interface.
The finitely many
continuous coercive branches therefore define the continuous coercive
function $\Hbar$ in \eqref{general:eq:piecewise-effective}.

Finally, by \cite[Theorem 3.1]{DaviniKosygina2017}, homogenization holds
for every $g\in\mathrm{UC}(\R^d)$ on the same probability-one event.
\end{proof}

\section{Higher-dimensional quasiconvex nonhomogenization}
\label{high:sec}

We prove Theorem~\ref{high:thm:main} using the solution $u_N$ of
\begin{equation}\label{high:eq:unit-main}
 (u_N)_t-N^{-1}\Delta u_N+H_N(x,Du_N,\omega)=0
 \quad\text{in }\R^d\times(0,\infty),\qquad u_N(x,0,\omega)=0.
\end{equation}
The rescaled solution $u^\eps(x,t,\omega)=\eps u_N(x/\eps,t/\eps,\omega)$
solves \eqref{high:eq:eps-pde}.

\subsection{Outline of the construction}\label{high:sec:outline}

The construction uses a periodic Hamiltonian on a small spatial scale and a random potential on a larger scale.

\emph{Step 1. A periodic equation whose effective Hamiltonian has a strict saddle point.}
Following Kosygina and Yilmaz~\cite{KY}, we choose a quasiconvex $G$ and
a periodic $V$ for which
$-\Delta\chi_p+G(p+D\chi_p)+V=h(p)$ has correctors that depend smoothly
on $p$ near zero.
The effective Hamiltonian $h$ has a strict maximum along one momentum
direction and a strict minimum along the transverse directions near
$p_0=0$. 

\emph{Step 2. A random medium with large cubes.}
The construction of Feldman and Souganidis~\cite{FS} gives a bounded
Lipschitz field $W$ with cubes of arbitrarily large size, close to the
origin relative to their size, on which it takes opposite extreme
values. The field $W$ is defined in Section~\ref{high:sec:outer}. A uniform phase $U$ extends the lattice translation action to
an ergodic action of $\R^d$. The strict saddle and these cubes give
smooth super- and subsolutions $\Phi_k^+$ and $\Phi_k^-$ of
$\Phi_t+h(D\Phi)+W=0$, with a constant $\gamma_0>0$ independent of $k$ in
\eqref{high:eq:outer-super}--\eqref{high:eq:outer-sub}, over two sequences of intervals $[0,T_k^+]$ and $[0,T_k^-]$. Their values at the origin grow
at different rates.

\emph{Step 3. Transfer to the original viscous equation.}
Fix a large integer $N$ and set
$H_N(x,p,\omega)=G(p)+V(N(x+U))+W(x,\omega)$ and $A=N^{-1}I_d$.
Both spatial terms use the same phase; an independent periodic phase
would not guarantee ergodicity. Define
\[
 \Phi_k^{\pm,N}(x,t)=\Phi_k^\pm(x,t)
 +\frac1N\chi_{D\Phi_k^\pm(x,t)}(N(x+U)).
\]
The cell equation cancels the leading periodic terms. The remaining
error is bounded by $C/N$, independently of $T_k^\pm$, so these differential
inequalities remain strict for sufficiently large fixed $N$.

\emph{Step 4. Comparison and rescaling.}
Comparison with the functions $\Phi_k^{\pm,N}$ shows that
$u_N(0,T)/T$ does not converge as $T\to\infty$. Since
$u^\eps(0,1)=u_N(0,1/\eps)/(1/\eps)$, the viscous equation does not
homogenize. The same $H_N$ homogenizes without diffusion by the
result of Gao~\cite{Gao2016Strain}.
In dimension one there is no transverse direction, so this construction using a strict saddle point is not available.

\subsection{A periodic quasiconvex Hamiltonian whose effective Hamiltonian has a strict saddle point}
\label{high:sec:periodic}

Kosygina and Yilmaz~\cite{KY} work in a periodic medium.
Proposition~\ref{high:prop:periodic} gives the construction used here: the microscopic Hamiltonian is quasiconvex, its
effective Hamiltonian has a strict saddle point, and the periodic equation
still homogenizes. We use their one-dimensional construction and the
extension step in \cite[Section~6]{KY}.

Write $\T^d=\R^d/\mathbb Z^d$ for the period torus and $\T=\T^1$.

\begin{proposition}\label{high:prop:periodic}
For every $d\geq2$ there are functions
\[
 G\in C^2(\R^d),
 \qquad V\in C^\infty(\T^d),
 \qquad F(y,p):=G(p)+V(y),
\]
and a point $p_0\in\R^d$
such that:
\begin{enumerate}[label=\textup{(\roman*)}]
\item $G$ is quasiconvex and superlinear;
\item for every $p\in\R^d$ there are a unique constant $h(p)$ and a
normalized periodic corrector $\chi_p$ solving
\begin{equation}\label{high:eq:cell}
  -\Delta_y\chi_p+F(y,p+D_y\chi_p)=h(p),
  \qquad \int_{\T^d}\chi_p(y)\,dy=0;
\end{equation}
\item $h$ is $C^2$ near $p_0$ and has a nondegenerate strict saddle there;
after a rotation,
\begin{equation}\label{high:eq:hessian-saddle}
 Dh(p_0)=0,\qquad D^2h(p_0)=\operatorname{diag}(-\kappa_1,\kappa_2,\ldots,\kappa_d)
 \quad\text{with all }\kappa_j>0;
\end{equation}
\item on a compact neighborhood $K$ of $p_0$, the correctors are smooth in
$y$, twice continuously differentiable in $p$, and satisfy
\begin{equation}\label{high:eq:corrector-bounds}
 \sup_{p\in K}
 \left(
  \|\chi_p\|_{C^3(\T^d)}
  +\|D_p\chi_p\|_{C^2(\T^d)}
  +\|D^2_{pp}\chi_p\|_{C^1(\T^d)}
 \right)<\infty.
\end{equation}
\end{enumerate}
\end{proposition}

\begin{proof}
Take
\begin{equation}\label{high:eq:explicit-G1}
 G_1(p):=p^2+3(1-\cos p),\qquad p\in\R.
\end{equation}
This smooth, even, superlinear function is positive away from zero.
Its derivatives are $G_1'(p)=2p+3\sin p$ and $G_1''(p)=2+3\cos p$.
Here $G_1'(p)>0$ for $p>0$, since $\sin p\geq0$ for $0<p\leq\pi$
and $2p-3>0$ for $p>\pi$. At $p=\pm\pi$, $G_1'(p)=\pm2\pi$ and
$G_1''(p)=-1$. Thus the conditions (2.8), (2.11), and the
higher-dimensional extension hypotheses of \cite{KY} hold.

We now define the potential $V_1$. Fix an odd, nondecreasing function
$S\in C^\infty(\R)$ such that
\[
 S(s)=1\quad(s\geq1),\qquad S(s)=-1\quad(s\leq-1).
\]
For $\ell\in(0,1)$, set
\begin{equation}\label{high:eq:chosen-profile}
 f_0(x):=-\pi S\!\left(\frac{\sin(2\pi x)}{\ell}\right),
 \qquad
 V_1(x):=f_0'(x)-G_1(f_0(x)).
\end{equation}
Both functions are smooth and one-periodic.  Also,
$f_0(x+\frac12)=-f_0(x)$.  Since $G_1'$ is odd, this symmetry gives
\begin{equation}\label{high:eq:profile-moments}
 \int_0^1f_0(x)\,dx=0,
 \qquad
 \int_0^1G_1'(f_0(x))\,dx=0.
\end{equation}

For $0<\alpha<1$, consider the smooth map
\[
 (f,h,\theta)\longmapsto
 \left(-f'+G_1(f)+V_1-h,\ \int_0^1f-\theta\right)
\]
from $(C^{1,\alpha}(\T)\times\R)\times\R$ to
$C^\alpha(\T)\times\R$. At $(f_0,0,0)$ its derivative in $(f,h)$ is
$(v,\mu)\mapsto(-v'+a_1v-\mu,\int_0^1v)$, where
$a_1=G_1'(f_0)$. With $I(x):=\int_0^xa_1(s)\,ds$ we have $I(1)=0$.
Given $b\in C^\alpha(\mathbb T)$ and $m\in\mathbb R$, the inverse of this linear map is given by
\[
 \begin{aligned}
 \mu&=-\frac{\int_0^1e^{-I}b}{\int_0^1e^{-I}},\\
 v(x)&=e^{I(x)}\left(v(0)-\int_0^xe^{-I(s)}(b(s)+\mu)\,ds\right),
 \end{aligned}
\]
where $\int_0^1v=m$ determines $v(0)$. This inverse is bounded from
$C^\alpha\times\R$ to $C^{1,\alpha}\times\R$. The smooth implicit
function theorem \cite[Theorem~15.1 and Corollary~15.1]{Deimling1985}
gives a smooth family $(f_\theta,h_1(\theta))$ satisfying
\begin{equation}\label{high:eq:f-theta}
 -f_\theta'(x)+G_1(f_\theta(x))+V_1(x)=h_1(\theta),
 \qquad
 \int_0^1f_\theta(x)\,dx=\theta.
\end{equation}
The ODE and its derivatives with respect to $\theta$ show that
$\theta\mapsto f_\theta$ is smooth with values in $C^m(\T)$ for every
$m=0,1,\ldots$, on the same interval of $\theta$. The corresponding
norms are bounded on compact subintervals.

Let $\chi_\theta$ be the unique mean-zero periodic antiderivative of
$f_\theta-\theta$. Then
\[
 f_\theta(x)=\theta+\chi_\theta'(x),\qquad
 -\chi_\theta''+G_1(\theta+\chi_\theta')+V_1=h_1(\theta),
 \qquad \int_0^1\chi_\theta(x)\,dx=0.
\]
At the slope
\begin{equation}\label{high:eq:theta-zero}
 \theta_0:=0,\qquad h_1(\theta_0)=0,
\end{equation}
equation \eqref{high:eq:chosen-profile} gives
$f_{\theta_0}=f_0$.
Define
\begin{equation}\label{high:eq:I-theta}
 I_\theta(x):=\int_0^xG_1'(f_\theta(s))\,ds.
\end{equation}
The second identity in \eqref{high:eq:profile-moments} says
$I_{\theta_0}(1)=0$.

We next prove strict concavity using the family
$(f_\theta,h_1(\theta))$ constructed above.
Set $q_\theta:=\partial_\theta f_\theta$.
Differentiating \eqref{high:eq:f-theta} gives
\[
 -q_\theta'+G_1'(f_\theta)q_\theta=h_1'(\theta),
 \qquad \int_0^1q_\theta(x)\,dx=1.
\]
Solving this linear equation with the integrating factor $e^{-I_\theta}$
and imposing periodicity yields
\begin{equation}\label{high:eq:first-derivative-identity}
 h_1'(\theta)\int_0^1e^{-I_\theta(x)}\,dx
 =q_\theta(0)\bigl(1-e^{-I_\theta(1)}\bigr).
\end{equation}
At $\theta=\theta_0$, this gives $h_1'(\theta_0)=0$, and the differential
equation gives
\begin{equation}\label{high:eq:q-positive}
 q_{\theta_0}(x)
 =\frac{e^{I_{\theta_0}(x)}}
 {\int_0^1e^{I_{\theta_0}(s)}\,ds}>0.
\end{equation}

It remains to choose $\ell$.  Let
\[
 A_\ell:=\{x\in[0,1]:|\sin(2\pi x)|<\ell\},
 \qquad
 K_*:=\max_{|p|\leq\pi}|G_1'(p)|.
\]
Then $|A_\ell|\to0$ as $\ell\downarrow0$,
$f_0=\pm\pi$ on $[0,1]\setminus A_\ell$, and
$G_1''(f_0)=-1$ there.  Since
$|I_{\theta_0}(x)|\leq K_*$, \eqref{high:eq:q-positive} implies
\[
 e^{-2K_*}\leq q_{\theta_0}(x)\leq e^{2K_*}.
\]
Also $|G_1''|\leq5$ on $[-\pi,\pi]$.  Thus,
\begin{align}
 \left.\partial_\theta I_\theta(1)\right|_{\theta=\theta_0}
 &=\int_0^1G_1''(f_0(x))q_{\theta_0}(x)\,dx \notag\\
 &\leq-(1-|A_\ell|)e^{-2K_*}
       +5|A_\ell|e^{2K_*}.                  \label{high:eq:I-negative}
\end{align}
Choose $\ell$ so small that the last expression is negative.  Differentiating
\eqref{high:eq:first-derivative-identity} at $\theta_0$, and using
$I_{\theta_0}(1)=h_1'(\theta_0)=0$, gives
\begin{equation}\label{high:eq:second-derivative-identity}
 h_1''(\theta_0)\int_0^1e^{-I_{\theta_0}(x)}\,dx
 =q_{\theta_0}(0)
  \left.\partial_\theta I_\theta(1)\right|_{\theta=\theta_0}.
\end{equation}
It follows from \eqref{high:eq:q-positive} and
\eqref{high:eq:I-negative} that
\begin{equation}\label{high:eq:h1-concave}
 h_1'(\theta_0)=0,\qquad h_1''(\theta_0)<0.
\end{equation}

Set $M:=-\inf_{p>0}G_1''(p)/(G_1'(p))^2$. This constant is finite
since $G_1''$ is positive near zero and $G_1''/(G_1')^2\to0$ as
$p\to\infty$. It is positive since $G_1''(\pi)<0$. Define
\[
 J(s):=\frac{-\log(1-s)-s}{M(d-1)},\qquad 0\leq s<1.
\]
Choose $c\in(0,1)$ such that $(f_\theta,h_1(\theta))$ is defined
for $\theta$ in a neighborhood of $[-c,c]$, and put
\[
 R_1:=1+\max_{\substack{|\theta|\leq c\\x\in[0,1]}}G_1(f_\theta(x)),
 \qquad R:=R_1+(d-1)J(c)+1,\qquad s_*:=J^{-1}(R).
\]
Then $c<s_*<1$. Set
\begin{equation}\label{high:eq:explicit-breve-G}
 \breve G(q):=
 \begin{cases}
  J(|q|),& |q|\leq s_*,\\[2mm]
  R+J'(s_*)(|q|-s_*)
  +\dfrac12J''(s_*)(|q|-s_*)^2,& |q|>s_*.
 \end{cases}
\end{equation}
Since $J''>M(d-1)(J')^2$ on $[0,1)$, this function is even, $C^2$,
strictly convex, and superlinear, with
\begin{equation}\label{high:eq:breve-G-curvature}
 \breve G(0)=\breve G'(0)=0,\qquad
 \breve G''(0)=\frac1{M(d-1)}>0.
\end{equation}
For
\[
 G_0(p):=G_1(p_1)+\sum_{j=2}^d\breve G(p_j),\qquad
 S_r:=\{p:G_0(p)\leq r\},
\]
\cite[Lemma~6.1]{KY} gives convexity of every $S_r$, $r\leq R$.

By the extension step in \cite[proof of Theorem~2.4, Section~6]{KY},
extend $G_0|_{S_R}$ to a quasiconvex, superlinear function
$G\in C^2(\R^d)$ such that $G=G_0$ on $S_R$ and $G(p)+V_1(y_1)$
satisfies \textup{(H1)}--\textup{(H2)} with suitable constants and some
exponent $\gamma>1$.

Set $V(y):=V_1(y_1)$, $Q:=[-c,c]^d$, and
$\chi_p(y):=\chi_{p_1}(y_1)$ for $p\in Q$. Then
\[
 \begin{aligned}
 p+D_y\chi_p(y)&=(f_{p_1}(y_1),p_2,\ldots,p_d),\\
 G_0(p+D_y\chi_p)&\leq(R_1-1)+(d-1)J(c)<R.
 \end{aligned}
\]
Hence each vector $p+D_y\chi_p$ lies in the interior of $S_R$, where
$G=G_0$, and the cell equation gives
\begin{equation}\label{high:eq:separable-effective}
 h(p)=h_1(p_1)+\sum_{j=2}^d\breve G(p_j).
\end{equation}
We also verify the cell problem for every $p\in\R^d$.
Choose $0<a_*\leq1$ and $b_1>0$ with $G(z)\geq a_*|z|-b_1$.
Let $\phi$ be the convolution of $|\cdot|$ with an even, nonnegative
smooth mollifier supported in $[-1,1]$, and put
\[
 \begin{aligned}
 m(s,t)&:=\frac{s+t-\phi(s-t)}2,\qquad C_L>2+\max_{|z|\leq L}G(z),\\
 G_L(z)&:=m\bigl(G(z),\sqrt{1+|z|^2}+C_L\bigr).
 \end{aligned}
\]
Then $G_L\in C^2$ is globally Lipschitz, equals $G$ on $B_L$, and
$G_L(z)\geq a_*|z|-b_1-1$ uniformly in $L$.
Indeed $\min\{s,t\}-1/2\leq m(s,t)\leq\min\{s,t\}$ and
$G_L=\sqrt{1+|z|^2}+C_L$ outside a compact set.
For $L>|p|$, \cite[Lemma~4.1]{Evans1992} and
\cite[Proposition~B.2]{KY} give a normalized periodic corrector
$\chi_L\in C^{2,\alpha}$ with
\[
 -\Delta\chi_L+G_L(p+D\chi_L)+V=\lambda_L,\qquad
 G(p)+\min V\leq\lambda_L\leq G(p)+\max V.
\]
Elliptic regularity \cite[Theorem~6.17, $k=1$]{GilbargTrudinger2001}
gives $\chi_L\in C^{3,\alpha}$. At a maximum of $|g_L|^2$,
where $g_L:=p+D\chi_L$, differentiation gives
\[
 D^2\chi_L\,g_L=0,\qquad
 |D^2\chi_L|^2\leq|g_L|\,\|DV\|_\infty,\qquad
 |\Delta\chi_L|^2\leq d|g_L|\,\|DV\|_\infty.
\]
The cell equation and the lower bound for $G_L$ therefore imply, at
that point,
\[
 a_*|g_L|\leq C_p+\sqrt{d|g_L|\,\|DV\|_\infty},\qquad
 C_p:=b_1+1+|G(p)|+2\|V\|_\infty.
\]
Young's inequality yields
$\|p+D\chi_L\|_\infty\leq R_p:=2C_p/a_*+d\|DV\|_\infty/a_*^2$,
independently of $L$. Take $L>\max\{|p|,R_p\}$. Then
$|p+D\chi_L(y)|\leq R_p<L$ for every $y\in\T^d$. Since $G_L=G$ on $B_L$,
\[
 G_L(p+D\chi_L(y))=G(p+D\chi_L(y))\qquad(y\in\T^d).
\]
Hence $-\Delta\chi_L+G(p+D\chi_L)+V=\lambda_L$, so
\eqref{high:eq:cell} holds with $\chi_p=\chi_L$ and $h(p)=\lambda_L$. Subtracting two cell equations and applying the
maximum principle gives equality of the constants; the strong maximum
principle \cite[Theorem~3.5]{GilbargTrudinger2001} and normalization give
uniqueness of the corrector. Comparison of cell equations gives local
Lipschitz continuity of $h$, and $h(p)\geq G(p)+\min V$ gives coercivity.
In particular, \eqref{high:eq:separable-effective} identifies $h$ on $Q$.

At
\[
 p_0:=(\theta_0,0,\ldots,0)=0,
\]
\eqref{high:eq:h1-concave}, \eqref{high:eq:breve-G-curvature}, and
\eqref{high:eq:separable-effective} give
\[
 D^2h(p_0)
 =\operatorname{diag}\left(
 h_1''(0),\frac1{M(d-1)},\ldots,\frac1{M(d-1)}\right).
\]
This is \eqref{high:eq:hessian-saddle} with exactly one negative eigenvalue.

On $Q$, the family $\chi_p(y)=\chi_{p_1}(y_1)$ is smooth in
$y$ and $p_1$ and independent of $p_2,\ldots,p_d$. The bounds for
this family and its derivatives on $K=[-c/2,c/2]^d$ give
\eqref{high:eq:corrector-bounds}. Moreover,
\eqref{high:eq:separable-effective} and $\breve G\in C^2$ give $h\in C^2$
near $p_0$.
\end{proof}

\subsection{The construction of the counterexample}
\label{high:sec:outer}

We first define the random medium for the barrier argument. We use the
construction of Feldman and Souganidis~\cite[Sections 2.3--2.4]{FS}.

\begin{definition}[The lattice probability space and its coordinates]\label{high:def:lattice-space}
Let $E_+$ and $E_-$ be the positive and negative eigenspaces of
$-D^2h(p_0)$, respectively, and let $P_+$ and $P_-$ be the orthogonal
projections. For the Hamiltonian in Proposition~\ref{high:prop:periodic},
$E_+=\operatorname{span}(e_1)$ and
$E_-=\operatorname{span}(e_2,\ldots,e_d)$. We use the lattice $\mathbb Z^d=\mathbb Z e_1+\cdots+\mathbb Z e_d$.
For every $j\in\mathbb Z^d$, we have $F(y+j,p)=F(y,p)$. On either subspace, $|z|_\infty$ is the maximum absolute
coordinate in the indicated basis; $|z|$ denotes the Euclidean norm.
Set
\[
 \mathbb D:=\{2^n:n=1,2,\ldots\},\qquad
 \nu(\{2^n\}):=(2^d-1)2^{-dn},\quad n\geq1.
\]
Give $\mathbb D$ the discrete topology. This is a probability measure, since
$(2^d-1)\sum_{n=1}^{\infty}2^{-dn}=1$. Define
\begin{equation}\label{high:eq:lattice-space}
 \Xi:=(\mathbb D\times\mathbb D)^{\mathbb Z^d},\qquad
 \mathcal G:=\bigotimes_{j\in\mathbb Z^d}2^{\mathbb D\times\mathbb D},
 \qquad
 \mathbb Q:=\bigotimes_{j\in\mathbb Z^d}(\nu\otimes\nu).
\end{equation}
Thus $\mathcal G$ is generated by cylinder sets, which depend on only
finitely many coordinates. For $\xi=((x_j,y_j))_{j\in\mathbb Z^d}\in\Xi$, let
\[
 \rv X_j(\xi):=x_j,\qquad \rv Y_j(\xi):=y_j.
\]
The entire family $\{\rv X_j,\rv Y_j:j\in\mathbb Z^d\}$ is mutually
independent under $\mathbb Q$, and each coordinate has law $\nu$.
$\rv X_j$ and $\rv Y_j$ are \emph{total side lengths}. They correspond to $X_j$ and $Y_j$ in \cite[Section 2.3]{FS}.
\end{definition}

\begin{definition}[Retained cubes and the lattice field]
At $j\in\mathbb Z^d$, the two candidate cubes are
\[
 \mathcal V_j(\xi):=\{j+z:z\in E_+,\ |z|_\infty\leq\rv Y_j(\xi)/2\},
 \qquad
 \mathcal H_j(\xi):=\{j+z:z\in E_-,\ |z|_\infty\leq\rv X_j(\xi)/2\}.
\]
Define a random mark $\rv M_j:\Xi\to\{-1,0,1\}$ by
\begin{equation}\label{high:eq:positive-mark}
 \rv M_j=1\quad\Longleftrightarrow\quad
 \left\{\begin{aligned}
 &\rv X_\ell<\max\{\rv Y_j,2|P_-(\ell-j)|_\infty\}\\
 &\text{for every }\ell\text{ with }
 |P_+(\ell-j)|_\infty\leq\rv Y_j/2;
 \end{aligned}\right.
\end{equation}
\begin{equation}\label{high:eq:negative-mark}
 \rv M_j=-1\quad\Longleftrightarrow\quad
 \left\{\begin{aligned}
 &\rv Y_\ell<\max\{\rv X_j,2|P_+(\ell-j)|_\infty\}\\
 &\text{for every }\ell\text{ with }
 |P_-(\ell-j)|_\infty\leq\rv X_j/2.
 \end{aligned}\right.
\end{equation}
\[
 \rv M_j=0
 \quad\Longleftrightarrow\quad
 \text{the conditions in \eqref{high:eq:positive-mark} and
 \eqref{high:eq:negative-mark} both fail}.
\]
Here and below $\ell\in\mathbb Z^d$ in these conditions, and we omit
$\xi$ from the coordinate variables. 

The retained random closed sets are
\[
 \mathcal V(\xi):=\bigcup_{\{j:\rv M_j(\xi)=1\}}\mathcal V_j(\xi),
 \qquad
 \mathcal H(\xi):=\bigcup_{\{j:\rv M_j(\xi)=-1\}}\mathcal H_j(\xi).
\]
Define
\begin{equation}\label{high:eq:lattice-potential}
 \widetilde W(x,\xi):=
 \max\{1-2\operatorname{dist}(x,\mathcal V(\xi)),0\}
 +\min\{-1+2\operatorname{dist}(x,\mathcal H(\xi)),0\}.
\end{equation}
We use $\operatorname{dist}(x,\varnothing)=+\infty$ here.
\end{definition}

The marking rules of \cite[Sections 2.3--2.4]{FS} exclude simultaneous
retention at one site and intersections between opposite retained
cubes. Since the fixed coordinates and interval endpoints are integers,
nonintersecting opposite cubes have distance at least one. The retained
unions are closed: each bounded box contains only finitely many distinct
intersections of cubes with the box. Consequently the distance formula gives
$|\widetilde W|\leq1$, $\widetilde W=1$ on $\mathcal V$,
$\widetilde W=-1$ on $\mathcal H$, and
$\operatorname{Lip}(\widetilde W)\leq2$.
Moreover, $\widetilde W$ is jointly measurable.

\begin{definition}
    Let $\mathbb T^d$ carry normalized Haar measure $m_{\mathbb T^d}$, and set
\[
 \Omega:=\Xi\times\mathbb T^d,\qquad
 \Pp:=\mathbb Q\otimes m_{\mathbb T^d}.
\]
Let $\mathcal F$ be the completion of the product Borel sigma-algebra.
For $\omega=(\xi,u)$, define $\rv U(\omega):=u$, represented in $[0,1)^d$;
extend $\rv X_j,\rv Y_j,\rv M_j$ to $\Omega$ by projection onto $\Xi$.
Thus $\rv U$ is uniform and independent of all lattice lengths. For a
deterministic constant $a_0>0$, put
\begin{equation}\label{high:eq:shifted-potential}
 W(x,\omega):=a_0\widetilde W(x+\rv U(\omega),\xi).
\end{equation}
The bounds are $|W|\leq a_0$ and $\operatorname{Lip}(W)\leq2a_0$.
For $m\in\mathbb Z^d$, define
$(\tau_m^{\mathbb Z}\xi)_j:=\xi_{j+m}$. The definitions give
\begin{equation}\label{high:eq:lattice-covariance}
 \widetilde W(x+m,\xi)=\widetilde W(x,\tau_m^{\mathbb Z}\xi).
\end{equation}
For $z\in\R^d$, write $u+z=m+u'$ with
$m\in\mathbb Z^d$ and $u'\in[0,1)^d$, and define
\begin{equation}\label{high:eq:suspension-action}
 \tau_z(\xi,u):=(\tau_m^{\mathbb Z}\xi,u').
\end{equation}
\end{definition}
We show that $(\tau_z)_{z\in \mathbb{R}^d}$ is ergodic.

\begin{proposition}\label{high:prop:translations}
The maps $(\tau_z)_{z\in\R^d}$ defined in
\eqref{high:eq:suspension-action} form a measure-preserving ergodic
translation group on $(\Omega,\mathcal F,\Pp)$.
The map $(z,\omega)\mapsto\tau_z\omega$ is jointly Borel measurable on
$\R^d\times\Omega$, and $W$ is stationary with respect to this group.
\end{proposition}

\begin{proof}
For $z,w\in\R^d$, write $u+z=m+u'$ and $u'+w=n+u''$, with
$m,n\in\mathbb Z^d$ and $u',u''\in[0,1)^d$. Then
\[
 u+z+w=m+n+u'',\qquad
 \tau_w(\tau_z(\xi,u))=(\tau_{m+n}^{\mathbb Z}\xi,u'')
 =\tau_{z+w}(\xi,u),\qquad \tau_0=\mathrm{id}.
\]
It is easy to see from \eqref{high:eq:suspension-action} that the map
$(z,\omega)\mapsto\tau_z\omega$ is jointly Borel measurable. Also, $\Omega=\Xi\times\T^d$ is Polish.

Since $\mathbb Q\circ(\tau_m^{\mathbb Z})^{-1}=\mathbb Q$, every bounded
nonnegative Borel function $\varphi$ satisfies
\[
\begin{aligned}
 \int_\Omega\varphi(\tau_z\omega)\,d\Pp(\omega)
 &=\sum_{m\in\mathbb Z^d}
 \int_{\substack{u\in[0,1)^d\\u+z-m\in[0,1)^d}}
 \int_\Xi\varphi(\tau_m^{\mathbb Z}\xi,u+z-m)\,d\mathbb Q(\xi)\,du\\
 &=\sum_{m\in\mathbb Z^d}
 \int_{\substack{v\in[0,1)^d\\v+m-z\in[0,1)^d}}
 \int_\Xi\varphi(\xi,v)\,d\mathbb Q(\xi)\,dv\\
 &=\int_\Omega\varphi(\omega)\,d\Pp(\omega).
\end{aligned}
\]
For a Borel set $N$ with $\Pp(N)=0$, the set $\tau_z^{-1}N$ is Borel
and satisfies $\Pp(\tau_z^{-1}N)=0$.
Thus each $\tau_z$ is measurable and preserves $\Pp$ on the completed
sigma-algebra $\mathcal F$ as well.

For cylinder events, sufficiently large lattice shifts make the coordinate
sets disjoint, so independence applies. The general case follows by
approximation by cylinder events.
\[
 \lim_{|m|\to\infty}
 \mathbb Q\bigl(B\cap(\tau_m^{\mathbb Z})^{-1}C\bigr)
 =\mathbb Q(B)\mathbb Q(C)\qquad(B,C\in\mathcal G).
\]
Let $E\in\mathcal F$ satisfy
$\Pp(E\mathbin{\triangle}\tau_z^{-1}E)=0$ for every $z\in\R^d$. Put
\[
 E_u:=\{\xi\in\Xi:(\xi,u)\in E\},\qquad
 f(u):=\mathbb Q(E_u)=\int_\Xi\mathbf1_E(\xi,u)\,d\mathbb Q(\xi).
\]
For almost every $u$, invariance under all integer translations gives
\[
 \mathbb Q\bigl(E_u\mathbin{\triangle}
 (\tau_m^{\mathbb Z})^{-1}E_u\bigr)=0\quad(m\in\mathbb Z^d),
 \qquad
 f(u)=\lim_{|m|\to\infty}
 \mathbb Q\bigl(E_u\cap(\tau_m^{\mathbb Z})^{-1}E_u\bigr)=f(u)^2.
\]
For each fixed $z\in\R^d$, write $u+z=m+u'$ as above. Invariance of
$E$ gives, for almost every $u$,
\[
 f(u')=\int_\Xi\mathbf1_E(\tau_m^{\mathbb Z}\xi,u')\,d\mathbb Q(\xi)
 =\int_\Xi\mathbf1_E(\xi,u)\,d\mathbb Q(\xi)=f(u).
\]
Integrating over the torus, with $u+v$ denoting torus addition, yields
\[
\begin{aligned}
 0&=\int_{\T^d}\int_{\T^d}|f(u+v)-f(u)|^2\,du\,dv\\
  &=2\int_{\T^d}f(u)^2\,du
    -2\left(\int_{\T^d}f(u)\,du\right)^2
   =2\Pp(E)(1-\Pp(E)).
\end{aligned}
\]
Hence $\Pp(E)\in\{0,1\}$.

Finally, \eqref{high:eq:lattice-covariance} gives
\[
\begin{aligned}
 W(x,\tau_z(\xi,u))
 &=a_0\widetilde W(x+u',\tau_m^{\mathbb Z}\xi)\\
 &=a_0\widetilde W(x+u'+m,\xi)
  =a_0\widetilde W(x+u+z,\xi)
  =W(x+z,(\xi,u)).
\end{aligned}
\]
\end{proof}

\begin{lemma}[Large cubes {\cite[Properties 1--2 and Sections 2.3--2.4]{FS}}]
\label{high:lem:long-plates}
Set $t_n:=2^n$, $\rv L_j^+:=\rv Y_j$, and $\rv L_j^-:=\rv X_j$.
There is an event $\Omega_{\mathrm{pl}}\in\mathcal F$ of probability one on
which the following holds for every $b>0$ and $\vartheta>0$. For each choice
of sign, there are strictly increasing integer-valued random indices
$\rv n_k^\pm\to\infty$ and random lattice sites
$\rv J_k^\pm\in\mathbb Z^d$ such that, with
$\rv C_k^\pm:=\rv J_k^\pm-\rv U$,
\[
 |\rv C_k^\pm|\leq\vartheta t_{\rv n_k^\pm},\qquad
 W(\rv C_k^\pm+z,\omega)=\pm a_0
 \quad\bigl(z\in E_\pm,\ |z|_\infty\leq b\,t_{\rv n_k^\pm}\bigr).
\]
The selected sites can be chosen to satisfy
\[
 \rv M_{\rv J_k^\pm}=\pm1,
 \qquad
 \rv L_{\rv J_k^\pm}^\pm\geq2b\,t_{\rv n_k^\pm}.
\]
\end{lemma}

\begin{proof}
See \cite[Properties~1--2 and Sections~2.3--2.4]{FS}.
\end{proof}

The conclusions for both signs hold on the same event for all positive
$b$ and $\vartheta$, with measurable selections.

We now construct smooth barriers for the two-scale argument.
Their strict differential inequalities and derivative bounds are uniform in the
selected random times and centers.

\begin{lemma}\label{high:lem:outer-barriers}
Let $h$ be continuous and coercive, $C^2$ on a neighborhood $K$ of $p_0$,
and have the strict saddle \eqref{high:eq:hessian-saddle}.
There are a deterministic constant $a_0>0$ for the bounded stationary
Lipschitz field $W$ in \eqref{high:eq:shifted-potential},
a constant $\gamma_0>0$, and an event $\Omega_0$ of probability one such
that the following holds. For every $\omega\in\Omega_0$ there are random
times $\rv T_k^\pm(\omega)\to\infty$ and smooth barriers
\[
 \Phi_k^\pm(\cdot,\cdot,\omega):\R^d\times
 [0,\rv T_k^\pm(\omega)]\to\R.
\]
They satisfy
\begin{align}
 (\Phi_k^+)_t+h(D\Phi_k^+)+W(x,\omega)&\geq3\gamma_0,
 \label{high:eq:outer-super}\\
 (\Phi_k^-)_t+h(D\Phi_k^-)+W(x,\omega)&\leq-3\gamma_0.
 \label{high:eq:outer-sub}
\end{align}
$W$ is bounded and Lipschitz uniformly in $\omega$.
There is a constant $C_0>0$, independent of $k$ and $\omega$, such that
\begin{align}
 \Phi_k^+(x,0)&\geq p_0\cdot x-C_0,
 &\Phi_k^-(x,0)&\leq p_0\cdot x+C_0
 \qquad\text{for all }x\in\R^d,                         \label{high:eq:outer-ordering}\\
 \Phi_k^+(0,\rv T_k^+)&\leq\bigl(-h(p_0)-2\gamma_0\bigr)\rv T_k^++C_0,
 &\Phi_k^-(0,\rv T_k^-)&\geq\bigl(-h(p_0)+2\gamma_0\bigr)\rv T_k^--C_0.
                                                               \label{high:eq:outer-endpoints}
\end{align}
Also,
\begin{equation}\label{high:eq:barrier-derivative-bounds}
 \sup_k\left(
 \|D\Phi_k^\pm\|_\infty
 +\|D^2\Phi_k^\pm\|_\infty
 +\|D^3\Phi_k^\pm\|_\infty
 +\|D(\Phi_k^\pm)_t\|_\infty
 \right)<\infty,
\end{equation}
with a deterministic upper bound independent of $\omega$,
and the gradients take values in the compact set $K$ from
Proposition~\ref{high:prop:periodic}.
\end{lemma}

\begin{proof}
Put $g(q):=h(p_0+q)-h(p_0)$ and use the splitting
$\R^d=E_+\oplus E_-$ from \eqref{high:eq:hessian-saddle}.
Write $\mathbb S(E):=\{e\in E:|e|=1\}$.
Taylor's formula gives $r,a_0>0$ such that
$\overline{B_{2r}(p_0)}\subset\operatorname{int}K$,
$g\leq-4a_0$ on $r\mathbb S(E_+)$, and
$g\geq4a_0$ on $r\mathbb S(E_-)$.
Fix $b_0\in(0,a_0/4)$. Uniform continuity and the signs of $g$ on $E_+$ and $E_-$ near the origin
give $\zeta\in(0,1)$ such that
\begin{align}
 g(q)&\leq-3a_0
 &&\text{if }\operatorname{dist}\bigl(q,r\mathbb S(E_+)\bigr)\leq\zeta r,
 \label{high:eq:outer-local-2}\\
 g(q)&\geq3a_0
 &&\text{if }\operatorname{dist}\bigl(q,r\mathbb S(E_-)\bigr)\leq\zeta r,
 \label{high:eq:outer-local-1}\\
 g(q)&\leq b_0
 &&\text{if }|P_+q|\leq r,\quad |P_-q|\leq\zeta r,
 \label{high:eq:outer-local-4}\\
 g(q)&\geq-b_0
 &&\text{if }|P_+q|\leq\zeta r,\quad |P_-q|\leq r.
 \label{high:eq:outer-local-3}
\end{align}
The last two inequalities follow from the signs of $g$ on the two
subspaces and uniform continuity on $\overline{B_{2r}(0)}$.
Choose $\gamma_0,\vartheta>0$ with
$6\gamma_0+r(1+\zeta)\vartheta<a_0-b_0$.
Apply Lemma~\ref{high:lem:long-plates} with $b=2a_0/(\zeta r)$ and
this $\vartheta$, and put
$\rv T_k^\pm:=2^{\rv n_k^\pm}$, $\rv Z_k^\pm:=\rv C_k^\pm$.
On $\Omega_0:=\Omega_{\mathrm{pl}}$, these times tend to infinity,
$|\rv Z_k^\pm|\leq\vartheta\rv T_k^\pm$, and
\begin{align}
 W(\rv Z_k^++z)&=a_0
 &&\left(z\in E_+,\ |z|_\infty\leq\frac{2a_0\rv T_k^+}{\zeta r}\right),
 \label{high:eq:tube-plus}\\
 W(\rv Z_k^-+z)&=-a_0
 &&\left(z\in E_-,\ |z|_\infty\leq\frac{2a_0\rv T_k^-}{\zeta r}\right).
 \label{high:eq:tube-minus}
\end{align}
Fix $\omega\in\Omega_0$. For $0\leq t\leq\rv T_k^\pm$,
define the barriers by
\begin{align*}
 \psi_k^+(x,t)
 &: =-(a_0-b_0)t+r|P_-(x-\rv Z_k^+)|\\*
 &\quad+\bigl(\zeta r|P_+(x-\rv Z_k^+)|+2a_0(t-\rv T_k^+)\bigr)_+
       +4\gamma_0t,\\
 \psi_k^-(x,t)
 &: =(a_0-b_0)t-r|P_+(x-\rv Z_k^-)|\\*
 &\quad-\bigl(\zeta r|P_-(x-\rv Z_k^-)|+2a_0(t-\rv T_k^-)\bigr)_+
       -4\gamma_0t.
\end{align*}
Replace every norm and positive part by, respectively,
\[
 A_\rho(z):=(|z|^2+\rho^2)^{1/2},\qquad
 P_\rho(s):=\tfrac12\bigl(s+(s^2+\rho^2)^{1/2}\bigr),
\]
obtaining $\psi_{k,\rho}^\pm$.
The bounds $|A_\rho-|\cdot||\leq\rho$,
$|P_\rho-s_+|\leq\rho/2$, $|DA_\rho|\leq1$, and
$0\leq P_\rho'\leq1$ give
$|\psi_{k,\rho}^\pm-\psi_k^\pm|\leq C\rho$ uniformly in $k,x,t$.
For fixed $\sigma\in(0,1/2)$, the derivative formulas also give
\[
 |DA_\rho(z)|<1-\sigma\ \Longrightarrow\ |z|\leq C_\sigma\rho,
 \qquad
 P_\rho'(S)\leq1-\sigma\ \Longrightarrow\ S\leq C_\sigma\rho.
\]

For $\psi_{k,\rho}^+$, set $z_\pm=P_\pm(x-\rv Z_k^+)$,
$\eta_\pm=DA_\rho(z_\pm)$, and
$\lambda=P_\rho'(S)$, where
$S=\zeta rA_\rho(z_+)+2a_0(t-\rv T_k^+)$.
Writing $q=D\psi_{k,\rho}^+$ and $s=(\psi_{k,\rho}^+)_t$, we have
\[
 q_+=\lambda\zeta r\eta_+,\qquad q_-=r\eta_-,\qquad
 s=-(a_0-b_0)+2a_0\lambda+4\gamma_0.
\]
If $|\eta_-|\geq1-\sigma$, replacing $r\eta_-$ by
$r\eta_-/|\eta_-|$ changes $q$ by at most $r\sigma$, and
\eqref{high:eq:outer-local-1} applies to $\lambda\zeta r\eta_++r\eta_-/|\eta_-|$.
Hence $g(q)\geq3a_0-\omega_g(r\sigma)$, where $\omega_g$ is a modulus
of continuity on $\overline{B_{2r}(0)}$. Since $\lambda\geq0$ and
$W(x)\geq-a_0$, we obtain
\[
\begin{aligned}
 s+g(q)+W(x)
 &\geq -(a_0-b_0)+2a_0\lambda+4\gamma_0
       +3a_0-\omega_g(r\sigma)-a_0\\
 &\geq 4\gamma_0+a_0+b_0-\omega_g(r\sigma).
\end{aligned}
\]

If $|\eta_-|<1-\sigma$ and $\lambda\leq1-\sigma$, then
$|z_-|\leq C_\sigma\rho$ and $S\leq C_\sigma\rho$.
Since $t\geq0$, this gives
$|z_+|_\infty\leq2a_0\rv T_k^+/(\zeta r)+C_\sigma\rho$.
Let $y$ be the point on the positive cube in \eqref{high:eq:tube-plus}
nearest to $x$. The preceding bounds give $|x-y|\leq C_\sigma\rho$
after increasing $C_\sigma$. Since $W(y)=a_0$, we have
$|W(x)-a_0|\leq\operatorname{Lip}(W)C_\sigma\rho$.
Since $0\leq\lambda\leq1$ and $|\eta_\pm|\leq1$,
we have $|P_+q|=\lambda\zeta r|\eta_+|\leq\zeta r$ and
$|P_-q|=r|\eta_-|\leq r$. Thus \eqref{high:eq:outer-local-3}
gives $g(q)\geq-b_0$, and therefore
\[
\begin{aligned}
 s+g(q)+W(x)
 &\geq -(a_0-b_0)+2a_0\lambda+4\gamma_0-b_0
       +a_0-\operatorname{Lip}(W)C_\sigma\rho\\
 &\geq 4\gamma_0-\operatorname{Lip}(W)C_\sigma\rho.
\end{aligned}
\]

In the remaining case, $|\eta_-|<1-\sigma$ and $\lambda>1-\sigma$.
The bounds $|P_+q|\leq\zeta r$ and $|P_-q|\leq r$ still hold, so
\eqref{high:eq:outer-local-3} gives $g(q)\geq-b_0$.
Using the global bound $W(x)\geq-a_0$, we obtain
\[
\begin{aligned}
 s+g(q)+W(x)
 &\geq -(a_0-b_0)+2a_0\lambda+4\gamma_0-b_0-a_0\\
 &=4\gamma_0-2a_0(1-\lambda)\\
 &\geq4\gamma_0-2a_0\sigma.
\end{aligned}
\]

For $\psi_{k,\rho}^-$, use $z_\pm=P_\pm(x-\rv Z_k^-)$,
$S=\zeta rA_\rho(z_-)+2a_0(t-\rv T_k^-)$, and the same definitions
of $\eta_\pm$ and $\lambda$. Now
\[
 q_+=-r\eta_+,\qquad q_-=-\lambda\zeta r\eta_-,\qquad
 s=(a_0-b_0)-2a_0\lambda-4\gamma_0.
\]
The corresponding three cases, with $E_+$ and $E_-$ interchanged,
use \eqref{high:eq:outer-local-2}, \eqref{high:eq:outer-local-4}, and
\eqref{high:eq:tube-minus}. They give the respective upper bounds
\[
 -4\gamma_0-a_0-b_0+\omega_g(r\sigma),\qquad
 -4\gamma_0+\operatorname{Lip}(W)C_\sigma\rho,\qquad
 -4\gamma_0+2a_0\sigma.
\]
Choose $\sigma$ so that $\omega_g(r\sigma),2a_0\sigma\leq\gamma_0$,
then fix $\rho>0$ so that
$\operatorname{Lip}(W)C_\sigma\rho\leq\gamma_0$.
These choices are independent of $k$ and yield residuals at least
$3\gamma_0$ for $\psi_{k,\rho}^+$ and at most $-3\gamma_0$ for
$\psi_{k,\rho}^-$.

Set $\Phi_k^\pm=p_0\cdot x-h(p_0)t+\psi_{k,\rho}^\pm$.
The definition of $g$ gives \eqref{high:eq:outer-super}--\eqref{high:eq:outer-sub}.
At time zero, $\psi_k^+\geq0$ and $\psi_k^-\leq0$; the uniform
$C\rho$ approximation gives \eqref{high:eq:outer-ordering}.
Nonnegativity of $A_\rho$ and $P_\rho$ also bounds
$\Phi_k^+-p_0\cdot x$ below and $\Phi_k^--p_0\cdot x$ above on
their respective finite time intervals.
At their respective endpoints, $|\rv Z_k^\pm|\leq\vartheta\rv T_k^\pm$ gives
\begin{align*}
 \Phi_k^+(0,\rv T_k^+)
 &\leq\bigl(-h(p_0)-(a_0-b_0)+4\gamma_0
       +r(1+\zeta)\vartheta\bigr)\rv T_k^++C\rho,\\
 \Phi_k^-(0,\rv T_k^-)
 &\geq\bigl(-h(p_0)+(a_0-b_0)-4\gamma_0
       -r(1+\zeta)\vartheta\bigr)\rv T_k^--C\rho.
\end{align*}
Our parameter choice gives \eqref{high:eq:outer-endpoints}, with a
deterministic $C_0$ independent of $k$.
For fixed $\rho$, the needed derivatives of $A_\rho,P_\rho$ are bounded,
and $k$ enters only through space and time translations.
Differentiation therefore gives \eqref{high:eq:barrier-derivative-bounds}
uniformly in $k$ and $\omega$.
The gradient formulas give
$D\Phi_k^\pm\in p_0+B_{2r}(0)\subset K$.
\end{proof}

\subsection{Adding periodic correctors to the super- and subsolutions}
\label{high:sec:lifting}

We choose both the microscopic period and the unit-scale diffusion
coefficient equal to $N^{-1}$. The periodic cell problem
\eqref{high:eq:cell} then appears with unit diffusion.

The next lemma transfers the barriers from the effective equation to the
original two-scale equation by adding the periodic correctors.
The error bound is independent of the length of the time interval and of $k$.
For large $N$, it is smaller than the constant $3\gamma_0$ in
Lemma~\ref{high:lem:outer-barriers}.

\begin{lemma}\label{high:lem:lifting}
Let $\Phi\in C^1_tC^3_x$ have gradient in $K$ and satisfy the derivative
bounds in \eqref{high:eq:barrier-derivative-bounds}.  For a phase $\upsilon\in\T^d$ define
\begin{equation}\label{high:eq:lift}
 \Phi^N(x,t)
 :=\Phi(x,t)+N^{-1}\chi_{D\Phi(x,t)}\big(N(x+\upsilon)\big).
\end{equation}
Then there is a constant $C$, depending only on the set $K$, the
corrector bounds, and the derivative bounds for $\Phi$, such that
\begin{align}
 & (\Phi^N)_t-N^{-1}\Delta\Phi^N
 +F\big(N(x+\upsilon),D\Phi^N\big)+W(x,\omega) \notag\\
 &\qquad
 =\Phi_t+h(D\Phi)+W(x,\omega)+R_N(x,t),
 \qquad |R_N(x,t)|\leq \frac{C}{N}.                   \label{high:eq:residual}
\end{align}
For each $M>0$, the constant $C$  can be chosen independently of the time interval $I$ and of $\Phi$, provided that $D\Phi\in K$ and $|D^2\Phi|+|D^3\Phi|+|D\Phi_t|\le M$ on $\R^d\times I$.
\end{lemma}

\begin{proof}
Write
\[
 q=D\Phi(x,t),\qquad y=N(x+\upsilon),\qquad \chi=\chi_q(y).
\]
Differentiating \eqref{high:eq:lift} yields
\begin{align}
 (\Phi^N)_t
 &=\Phi_t+N^{-1}D_p\chi_q(y)\cdot D\Phi_t,
 \label{high:eq:time-chain}\\
 D\Phi^N
 &=q+D_y\chi_q(y)
   +N^{-1}(D^2\Phi)^T D_p\chi_q(y),
 \label{high:eq:gradient-chain}\\
 N^{-1}\Delta\Phi^N
 &=\Delta_y\chi_q(y)+E_N,                    \label{high:eq:laplace-chain}
\end{align}
In coordinates, summing over $i,k,\ell\in\{1,\ldots,d\}$,
\begin{align*}
 E_N
 &=\frac1N\left(
   \Delta\Phi
   +2(\partial^2_{y_i p_k}\chi_q)\partial^2_{ik}\Phi\right)\\
 &\quad+\frac1{N^2}\left(
   (\partial^2_{p_kp_\ell}\chi_q)
     \partial^2_{ik}\Phi\,\partial^2_{i\ell}\Phi
   +(\partial_{p_k}\chi_q)\partial_i\partial^2_{ik}\Phi\right).
\end{align*}
Every factor is uniformly bounded by \eqref{high:eq:corrector-bounds}
and \eqref{high:eq:barrier-derivative-bounds}.
Since $N\geq1$, we get $|E_N|\leq C_1/N$, where $C_1$ is independent
of the length of the time interval and of the choice of function in such a family.

Let
\[
 r_N=N^{-1}(D^2\Phi)^T D_p\chi_q(y).
\]
Choose the radius
\[
 R_*:=1+\sup_{p\in K}
       \bigl(|p|+\|D_y\chi_p\|_\infty\bigr)
       +\|D^2\Phi\|_\infty
          \sup_{p\in K}\|D_p\chi_p\|_\infty.
\]
For every $N\geq1$, both $q+D_y\chi_q(y)$ and
$q+D_y\chi_q(y)+r_N$ lie in $B_{R_*}$.
For a barrier family with the stated uniform derivative bounds,
$R_*$ is deterministic and independent of $N$, the choice of function in
the family, $\omega$, and the length of the time interval.
The local Lipschitz bound for $F=G+V$ with respect to $p$ on this ball gives
\begin{equation}\label{high:eq:F-error}
 \left|F(y,q+D_y\chi_q+r_N)-F(y,q+D_y\chi_q)\right|
 \leq\frac{C_2}{N}.
\end{equation}
The gradient formula \eqref{high:eq:gradient-chain} also bounds
$D\Phi^N$ by $R_*$.

The corrector term has absolute value at most
$N^{-1}\sup_{p\in K}\|\chi_p\|_\infty$. Thus, on each finite time interval,
$\Phi^N-p_0\cdot x$ is bounded below if $\Phi-p_0\cdot x$ is bounded below,
and bounded above if $\Phi-p_0\cdot x$ is bounded above.
Substituting \eqref{high:eq:time-chain}--\eqref{high:eq:F-error} and the cell equation
\eqref{high:eq:cell}, namely
\[
 -\Delta_y\chi_q(y)+F(y,q+D_y\chi_q(y))=h(q),
\]
gives \eqref{high:eq:residual}. The remainder $R_N$ is the sum of
$N^{-1}D_p\chi_q\cdot D\Phi_t$, $-E_N$, and the difference in
\eqref{high:eq:F-error}. Therefore
$|R_N|\leq(C_1+C_2+C_3)/N$, where $C_3$ bounds
$D_p\chi_q\cdot D\Phi_t$.
\end{proof}

\subsection{Stationarity of the combined coefficients}
\label{high:sec:stationarity}

A fixed periodic phase does not give a stationary law under all
translations. An independent uniform phase would give stationarity, but
the product of two ergodic actions need not be ergodic.
We therefore use the random phase $\rv U$ from the construction of $W$.

For an integer $N\geq1$, define
\begin{equation}\label{high:eq:combined-H}
 H_N(x,p,\omega)
 :=F\bigl(N(x+\rv U(\omega)),p\bigr)+W(x,\omega).
\end{equation}
Both terms use the same random phase. We do not introduce an independent
phase for the periodic coefficient.

\begin{lemma}\label{high:lem:stationary}
The Hamiltonian $H_N$ in \eqref{high:eq:combined-H} is stationary with
respect to the measure-preserving ergodic translation group
$(\tau_z)_{z\in\R^d}$ defined in \eqref{high:eq:suspension-action}.
It is pointwise quasiconvex in $p$ and
satisfies the growth and continuity bounds in parts~\textup{(i)}--\textup{(ii)} of
Theorem~\ref{high:thm:main}.
\end{lemma}

\begin{proof}
By Proposition~\ref{high:prop:translations}, the group
$(\tau_z)_{z\in\R^d}$ is measure-preserving and ergodic, and
$W(x+z,\omega)=W(x,\tau_z\omega)$.
Write $u+z=m+u'$ with $m\in\mathbb Z^d$ and $u'\in[0,1)^d$.
Then $\tau_z(\xi,u)=(\tau_m^{\mathbb Z}\xi,u')$.
Periodicity and integer $N$ give
\[
 F\bigl(N(x+z+u),p\bigr)
 =F\bigl(N(x+u')+Nm,p\bigr)=F\bigl(N(x+u'),p\bigr).
\]
Thus $H_N(x+z,p,\omega)=H_N(x,p,\tau_z\omega)$.
This proves stationarity of $H_N$.

For fixed $(x,\omega)$, $H_N$ differs from $G$ by a bounded scalar
independent of $p$. Its sublevel sets are convex, and the growth and
continuity bounds of the extension $G$ give
part~\textup{(ii)} of Theorem~\ref{high:thm:main}, after adjusting the
deterministic constants. Finally,
\[
 |H_N(x,p,\omega)-H_N(y,p,\omega)|
 \leq\bigl(N\operatorname{Lip}(V)+\operatorname{Lip}(W)\bigr)|x-y|,
\]
which is stronger than the required spatial bound.
\end{proof}

\subsection{Proof of the counterexample}

\begin{proof}[Proof of Theorem~\ref{high:thm:main}]

For $n,k\in\mathbb N$ and each choice of sign, let
$R_{k,n}^\pm(x,t,\omega)$ be the remainder in
\eqref{high:eq:residual} with $\Phi=\Phi_k^\pm(\cdot,\cdot,\omega)$,
$N=n$, and $\upsilon=\rv U(\omega)$. Combining
\eqref{high:eq:barrier-derivative-bounds} and \eqref{high:eq:residual},
we obtain a deterministic constant $C_*>0$ such that
\[
 \bigl|R_{k,n}^\pm(x,t,\omega)\bigr|\leq\frac{C_*}{n}
\]
for every $n,k\in\mathbb N$, $\omega\in\Omega_0$, $x\in\R^d$, and
$0\leq t\leq\rv T_k^\pm(\omega)$.
Choose $N\in\mathbb N$ with $N\geq d$ and $N>C_*/\gamma_0$. Then
\begin{equation}\label{high:eq:N-choice}
 \frac{C_*}{N}<\gamma_0.
\end{equation}
Define $H_N$ by \eqref{high:eq:combined-H} and set $a=N^{-1}$.  By
Lemma~\ref{high:lem:stationary}, $H_N$ is stationary with respect to the
measure-preserving ergodic translation group $(\tau_z)_{z\in\R^d}$,
is pointwise quasiconvex in $p$, and satisfies the superlinear growth and
regularity assertions in parts~\textup{(i)}--\textup{(ii)} of
Theorem~\ref{high:thm:main}.

Fix $\omega=(\xi,u)\in\Omega_0$ and write $u=\rv U(\omega)$.
Thus both the configuration $\xi$ and the phase $u$ are fixed.
By Lemma~\ref{one:lem:wellposed-uc}, the solution $u_N$ of
\eqref{high:eq:unit-main} is bounded and uniformly continuous on
$\R^d\times[0,T]$ for every $T>0$. The saddle point $p_0$ in
Proposition~\ref{high:prop:periodic} is zero, so $p_0\cdot x=u_N(x,0,\omega)$.
Set
\[
 \mathcal L_N[v]:=v_t-N^{-1}\Delta v+H_N(x,Dv,\omega).
\]
Put $M_\chi:=\sup_{p\in K}\|\chi_p\|_\infty$ and
$B_N:=C_0+M_\chi/N$. For each sign and $k$, on
$\R^d\times[0,\rv T_k^\pm]$ define
\begin{equation}\label{high:eq:lifted-barriers}
 \Phi_k^{\pm,N}(x,t,\omega)
 :=\Phi_k^\pm(x,t,\omega)
   +N^{-1}\chi_{D\Phi_k^\pm(x,t,\omega)}\bigl(N(x+u)\bigr).
\end{equation}
This uses the mean-zero periodic corrector and effective Hamiltonian $h$
from Proposition~\ref{high:prop:periodic}, and is well defined because
$D\Phi_k^\pm\in K$.

Lemma~\ref{high:lem:lifting}, \eqref{high:eq:outer-super}--\eqref{high:eq:outer-sub},
and \eqref{high:eq:N-choice} give
\[
 \mathcal L_N[\Phi_k^{+,N}]\geq2\gamma_0,\qquad
 \mathcal L_N[\Phi_k^{-,N}]\leq-2\gamma_0.
\]
The corrector is bounded by $M_\chi/N$, so
\eqref{high:eq:outer-ordering} gives $\overline S(x,0)\geq p_0\cdot x$ and
$\underline S(x,0)\leq p_0\cdot x$, where
$\overline S:=\Phi_k^{+,N}+B_N$ and $\underline S:=\Phi_k^{-,N}-B_N$.
With the comparison principle \cite[Proposition 1.4]{Davini2019}, we have
\begin{align*}
 u_N(x,t)&\leq\overline S(x,t)
 &&(x\in\R^d,\ 0\leq t\leq\rv T_k^+),\\
 \underline S(x,t)&\leq u_N(x,t)
 &&(x\in\R^d,\ 0\leq t\leq\rv T_k^-).
\end{align*}
In particular,
\begin{align*}
 u_N(0,\rv T_k^+)&\leq\Phi_k^{+,N}(0,\rv T_k^+)+B_N,\\
 u_N(0,\rv T_k^-)&\geq\Phi_k^{-,N}(0,\rv T_k^-)-B_N.
\end{align*}
Using again the bound $M_\chi/N$ on the corrector term and then
\eqref{high:eq:outer-endpoints}, we obtain
\begin{align*}
 u_N(0,\rv T_k^+)
 &\leq\bigl(-h(p_0)-2\gamma_0\bigr)\rv T_k^++2B_N,\\
 u_N(0,\rv T_k^-)
 &\geq\bigl(-h(p_0)+2\gamma_0\bigr)\rv T_k^--2B_N.
\end{align*}
Once $N$ is fixed, $B_N$ is independent of $k$.
For each $t>0$, set $\eps_k^\pm:=t/\rv T_k^\pm$. The rescaling gives
\[
 u^{\eps_k^\pm}(0,t,\omega)
 =t\,\frac{u_N(0,\rv T_k^\pm,\omega)}{\rv T_k^\pm}.
\]
The endpoint estimates give
\begin{align*}
 \limsup_{k\to\infty} u^{\eps_k^+}(0,t,\omega)
 &\leq t\bigl(-h(p_0)-2\gamma_0\bigr),\\
 \liminf_{k\to\infty} u^{\eps_k^-}(0,t,\omega)
 &\geq t\bigl(-h(p_0)+2\gamma_0\bigr).
\end{align*}
Taking $t=1$ gives \eqref{high:eq:separation} with
$c_-=-h(p_0)-\gamma_0$ and $c_+=-h(p_0)+\gamma_0$.
The same inequalities give nonconvergence at every $t>0$ on $\Omega_0$.

The Hamiltonian $H_N$ is quasiconvex in $p$, stationary under the
measure-preserving ergodic translation group, uniformly coercive, and
uniformly continuous on bounded momentum sets. Hence the inviscid equation
with the same $H_N$ homogenizes by Gao~\cite{Gao2016Strain}.
Davini and Kosygina~\cite[Theorem~3.1]{DaviniKosygina2017} extend the
conclusion to every $g\in\mathrm{UC}(\R^d)$, including unbounded data.
\end{proof}

\section*{Acknowledgements}

The author learned of these questions from Elena Kosygina's talk at the
workshop \emph{Homogenization in PDE and Stochastic Processes}, held at
the Research Institute for Mathematical Sciences (RIMS), Kyoto University,
on August 24--26, 2026. The author thanks her for presenting the questions
and for helpful discussions. The author thanks Hiroyoshi Mitake for his advice and encouragement. The author also thanks Panrui Ni for his helpful comment.

ChatGPT 6-Astra suggested the construction of the counterexample in
Theorem~\ref{high:thm:main} and helped revise the writing throughout the
manuscript.  AI-assisted checks do not replace the author's verification. The author is responsible for checking all mathematical statements,
proofs, and references and takes full responsibility for the paper.

\section*{Declarations}

\noindent {\bf Conflict of interest statement:} The author declares no
conflict of interest.

\medskip

\noindent {\bf Data availability statement:} Data sharing is not applicable
to this article because no datasets were generated or analyzed in this study.

\bibliography{references}

\end{document}